\documentclass[14pt,dvipsnames]{extarticle}

\usepackage[left=2cm,top=2cm,right=2cm,bottom=20mm]{geometry}
\usepackage[T1]{fontenc}
\usepackage[utf8]{inputenc}
\usepackage[cmintegrals,cmbraces]{newtxmath}
\usepackage[lining]{ebgaramond}
\usepackage{ebgaramond-maths}
\usepackage{euscript}
\usepackage{mathtools}
\makeatletter
\DeclareSymbolFont{ntxletters}{OML}{ntxmi}{m}{it}
\SetSymbolFont{ntxletters}{bold}{OML}{ntxmi}{b}{it}
\re@DeclareMathSymbol{\partial}{\mathord}{ntxletters}{"40}
\re@DeclareMathSymbol{\epsilon}{\mathord}{ntxletters}{"0F}
\re@DeclareMathSymbol{\wp}{\mathord}{ntxletters}{"7D}
\makeatother
\usepackage{graphicx}
\usepackage[figurename=Fig.]{caption}
\usepackage{ifpdf}
\ifpdf
  \usepackage[tracking=true,letterspace=50]{microtype}
  \SetTracking{encoding=T1,shape=sc}{50}
\else
  \usepackage[tracking=false]{microtype}
\fi

\usepackage{amsthm}
\usepackage{array,booktabs}
\usepackage{enumitem}
\usepackage{needspace}
\usepackage{xcolor}
\usepackage{tocloft}
\usepackage{csquotes}

\usepackage[explicit]{titlesec}
\usepackage{tikz}

\titleformat{\section}[block]
  {\normalfont\Large\bfseries\filcenter} 
  {}
  {0pt}
  {\thesection.\hspace{0.45em}#1}

\titleformat{name=\section,numberless}[block]
  {\normalfont\Large\bfseries\filcenter}
  {}
  {0pt}
  {#1}

\titlespacing*{\section}
  {0pt}
  {3ex plus 0.3ex minus 0.2ex}
  {2.5ex}

\usepackage{hyperref}
\usepackage[nameinlink,capitalise,noabbrev]{cleveref}
\definecolor{paperred}{RGB}{125,18,18}
\hypersetup{
  colorlinks=true,
  linkcolor={red!50!black},
  citecolor={blue!50!black},
  urlcolor={blue!80!black},
  pdfauthor={Mikhail Kornev},
  pdftitle={Dimers and n-Valued Groups}
}

\setlist{nosep}
\allowdisplaybreaks
\theoremstyle{plain}
\newtheorem{theorem}{Theorem}[subsection]
\renewcommand{\thetheorem}{\ifnum\value{subsection}=0\relax\thesection.\arabic{theorem}\else\thesubsection.\arabic{theorem}\fi}

\newtheorem{proposition}[theorem]{Proposition}
\newtheorem{lemma}[theorem]{Lemma}
\newtheorem{corollary}[theorem]{Corollary}
\theoremstyle{definition}
\newtheorem{definition}[theorem]{Definition}
\newtheorem{example}[theorem]{Example}

\theoremstyle{remark}
\newtheorem{remark}[theorem]{Remark}

\makeatletter
\renewenvironment{proof}[1][\proofname]{
  \par\pushQED{\qed}\normalfont
  \topsep6\p@\@plus6\p@\relax
  \trivlist\item[\hskip\labelsep\bfseries\itshape #1\@addpunct{.}]
}{\popQED\endtrivlist\@endpefalse}
\makeatother

\let\phi\varphi

\DeclareMathOperator{\Log}{Log}
\DeclareMathOperator{\conv}{conv}
\DeclareMathOperator{\sgn}{sgn}
\DeclareMathOperator{\Sym}{Sym}
\DeclareMathOperator{\inv}{inv}
\DeclareMathOperator{\supp}{supp}
\newcommand{\G}{\mathbb G}
\newcommand{\dd}{\mathop{}\!\mathrm d}

\title{\bfseries Dimers and \(\boldsymbol{n}\)-Valued Groups}
\author{Mikhail Kornev}
\date{}

\begin{document}
\maketitle

\begin{abstract}
We relate algebraic $n$-valued laws to Harnack curves and dimer models on a two-dimensional torus. Gaussian coefficient deformations associated with
positive-semidefinite quadratic forms preserve the Harnack property,
and every nonzero coefficient row of a reduced real Harnack
polynomial is real-rooted. This also gives real-rooted coefficient rows
for resultants with separated real roots. For the $n$-valued laws, we determine the
support and coefficient signs in the original and elementary
symmetric bases. The signs are governed by spin structures on the
dimer torus, while absolute coefficients are partition functions at
fixed flux. The absolute coefficient rows are log-concave.
In the original basis, the largest absolute coefficients occur
exactly at balanced exponent triples. In the elementary symmetric
basis, the logarithms of absolute coefficients form concave
arcs in reversed lexicographic order. The first coefficient has
absolute value greater than the sum of the absolute values of all
the others.
\end{abstract}

\tableofcontents
\thispagestyle{empty}

\section{Introduction}\label{sec:introduction}

The elementary $n$-valued group $\G_n$ is obtained from the additive
group $(\mathbb C,+)$ by the coset construction for the action of
the $n$th roots of unity. Its multiplication is encoded by a
polynomial whose symmetric homogeneous normalization is
$p_n(x,y,z)$, of degree $n$. These
$n$-valued laws belong to the theory of multivalued groups introduced by
Buchstaber and Novikov \cite{BN71}; their elementary construction and
coefficient problems are discussed in Buchstaber's survey
\cite[\S 5]{Buc06}. In particular, that survey asks how to recognize
zero coefficients and how to describe the Newton polytope. The
arithmetic and determinant structure of these laws is
developed in \cite{BuchstaberKornev2026}.

The coefficient question becomes especially interesting in elementary
symmetric coordinates. Write
\[
 e_1=x+y+z,\qquad e_2=xy+yz+zx,\qquad e_3=xyz,
\]
and distinguish the symmetric-coordinate expression by a capital letter:
\begin{equation}\label{eq:intro-coefficients}
 p_n(x,y,z)=P_n(e_1,e_2,e_3)
 =\sum_{i+2j+3k=n}b_{i,j,k}^{(n)}e_1^ie_2^je_3^k.
\end{equation}
Here $i,j,k$ are nonnegative integers. We use $a_{i,j,k}^{(n)}$ for
coefficients in the original variables and $b_{i,j,k}^{(n)}$ for
coefficients in the elementary symmetric variables.
Brackets denote coefficient extraction: $[x^iy^j]F$ is the scalar
coefficient of that monomial, whereas $[y^j]F(x,y)$ is the coefficient
polynomial in $x$. For a monomial $\mathfrak m$ in $e_1,e_2,e_3$,
$[\mathfrak m]P_n$ denotes its scalar coefficient. All logarithms are natural.

Bardakov and Kozlovskaya conjectured that all the displayed coefficients are nonzero when $n$
is even \cite[Conjecture 3.3(2)]{BardakovKozlovskaya2023}.
Odd orders behave differently: terms involving $e_2$ but not $e_3$
vanish. The nonzero coefficients exhibit a regular sign pattern, and
their rows satisfy stronger restrictions than signs alone suggest.

The purpose of this paper is to explain these properties through
Harnack geometry and dimers. The two polynomial presentations have
distinct Harnack realizations. First,
$p_n(x,y,1)$ is the spectral polynomial of the uniform $n\times n$
honeycomb graph on a torus, by \eqref{eq:group-honeycomb}. Second, the affine equation
\[
 F_n(u,v)=P_n(1,u,v)
\]
also defines a rational simple Harnack curve for $n\ge4$, as proved in
Theorem~\ref{thm:symmetric-harnack}.
Proposition~\ref{prop:group-parametrization} gives its explicit rational
parametrization. The positive dimer realization of Harnack curves
connects both presentations with coefficient signs and nonvanishing.

Both coefficient laws have a common toric interpretation. The support
is saturated in the affine exponent lattice, and the signs form an
affine quadratic refinement of the mod-$2$ intersection pairing on
the dimer torus. The absolute coefficients are partition functions
at fixed integral flux. Theorem~\ref{thm:harnack-support-sign}
collects these consequences of dimer and spin-structure theory in
the form used for the two presentations of the $n$-valued law.

Our general real-rootedness result is Theorem~\ref{thm:coefficient-rows}.
Real Harnack polynomials are defined in Definition~\ref{def:harnack}.
If $F(x,y)=\sum_k Q_k(x)y^k$ is such a polynomial, then every
nonzero $Q_k$ has only real zeros, counted with multiplicity.
In the polynomial case there are exactly $\deg Q_k$ real zeros;
for Laurent polynomials the assertion concerns zeros in $\mathbb C^*$.

The main ingredient in the proof of
Theorem~\ref{thm:coefficient-rows} is
Theorem~\ref{thm:gaussian-harnack}. It states that the deformation
$F_t(x,y)=\sum_{i,j}e^{-t\mathcal Q(i,j)}[x^iy^j]F\,x^iy^j$
preserves the Harnack property for every positive-semidefinite
quadratic form $\mathcal Q$ on $\mathbb R^2$ and $t\ge0$.

We also apply these results to minimal polynomials over function fields.
Let $a,b$ be monic real-rooted polynomials of arbitrary degrees.
Theorem~\ref{thm:separated-resultant-rows} identifies
$\operatorname{Res}_t(a(t)-x,b(z-t)-y)$ as the minimal polynomial
over $\mathbb R(x,y)$ of $\xi+\eta$, where $a(\xi)=x$ and
$b(\eta)=y$. Every nonzero coefficient row of its slice $z=s$ is
real-rooted whenever $s$ exceeds the sum of the largest zeros of
$a$ and $b$. Taking $a(t)=b(t)=t^n$ and passing to the $n$th power
of the sum recovers the elementary $n$-valued law in the symmetric
normalization $p_n(x,y,z)$.

In the original expansion
$p_n=\sum_{i+j+k=n}a_{i,j,k}^{(n)}x^iy^jz^k$, every
monomial occurs, with sign $(-1)^{ij+ik+jk}$. The coefficient of
$z^k$, evaluated at $(x,y)=(1,u)$, is a palindromic polynomial of
degree $n-k$ whose roots are real, nonzero, and of sign $(-1)^{n-k}$.
Its absolute coefficient row is strictly log-concave when its degree
is at least two, by Theorem~\ref{thm:original-coefficients}.
Symmetry then shows that the global maxima occur exactly when the
three exponents differ by at most one;
see Corollary~\ref{cor:balanced-maximum}.

Applied to $F_n$, Theorem~\ref{thm:coefficient-rows} gives the complete answer for the
$e_3$-coefficient polynomials;
see Corollary~\ref{cor:group-coefficient-rows}. If
\[
 F_n(u,v)=\sum_{k=0}^{\lfloor n/3\rfloor}Q_{n,k}(u)v^k,
 \qquad Q_{n,k}(u)=[v^k]F_n(u,v),
\]
then every $Q_{n,k}$ is real-rooted. For $k\ge1$ its degree is
$\lfloor(n-3k)/2\rfloor$, and all its roots, when present, have
sign $(-1)^{n+k}$. The zeroth rows are
\[
 Q_{2m,0}(u)=(1-4u)^m,\qquad Q_{2m+1,0}(u)=1.
\]
Thus multiplicities are intrinsic to the statement.
Symmetry and radicality alone do not ensure these row properties,
even in the homogeneous case; see Example~\ref{ex:radical-symmetric-rows}.
Example~\ref{ex:pure-radical-symmetric-rows} gives a nonhomogeneous
counterexample in $\mathbb Z[x^{1/4},y^{1/4}]$.

We also obtain the exact coefficient laws in
Theorem~\ref{thm:symmetric-sign-support}. For every admissible triple
$i+2j+3k=n$,
\begin{equation}\label{eq:intro-vanishing}
 b_{i,j,k}^{(n)}=0
 \quad\Longleftrightarrow\quad
 n\text{ is odd},\quad k=0,\quad j>0.
\end{equation}
For every other triple,
\begin{equation}\label{eq:intro-sign}
 \sgn b_{i,j,k}^{(n)}=(-1)^{jk+(n+1)j+k}.
\end{equation}
The bilinear term $jk$ is the quadratic sign of a toroidal Kasteleyn
determinant. The affine terms give the dependence on the order $n$
and the chosen normalization.

\begin{figure}[htbp]
\centering
\begin{tikzpicture}[x=0.155cm,y=0.016cm,font=\small]
\begin{scope}[yshift=0cm]
\fill[paperred] (1,253.087197) circle (2.3pt);
\fill[gray!7] (1.5,0) rectangle (4.5,280);
\draw[gray!35,densely dotted] (1.5,0)--(1.5,280);
\draw[black!75,line width=0.45pt] plot coordinates {(2,251.259070) (3,249.385448) (4,244.929178)};
\fill[black!75] (2,251.259070) circle (1.0pt);
\fill[black!75] (3,249.385448) circle (1.0pt);
\fill[black!75] (4,244.929178) circle (1.0pt);
\draw[gray!35,densely dotted] (4.5,0)--(4.5,280);
\draw[black!75,line width=0.45pt] plot coordinates {(5,244.649612) (6,242.250512) (7,236.939110) (8,228.847010)};
\fill[black!75] (5,244.649612) circle (1.0pt);
\fill[black!75] (6,242.250512) circle (1.0pt);
\fill[black!75] (7,236.939110) circle (1.0pt);
\fill[black!75] (8,228.847010) circle (1.0pt);
\fill[gray!7] (8.5,0) rectangle (14.5,280);
\draw[gray!35,densely dotted] (8.5,0)--(8.5,280);
\draw[black!75,line width=0.45pt] plot coordinates {(9,236.283319) (10,234.788750) (11,231.329939) (12,225.627958) (13,217.424901) (14,206.472187)};
\fill[black!75] (9,236.283319) circle (1.0pt);
\fill[black!75] (10,234.788750) circle (1.0pt);
\fill[black!75] (11,231.329939) circle (1.0pt);
\fill[black!75] (12,225.627958) circle (1.0pt);
\fill[black!75] (13,217.424901) circle (1.0pt);
\fill[black!75] (14,206.472187) circle (1.0pt);
\draw[gray!35,densely dotted] (14.5,0)--(14.5,280);
\draw[black!75,line width=0.45pt] plot coordinates {(15,220.974534) (16,219.633322) (17,216.027497) (18,210.351043) (19,202.497081) (20,192.208627) (21,179.086626)};
\fill[black!75] (15,220.974534) circle (1.0pt);
\fill[black!75] (16,219.633322) circle (1.0pt);
\fill[black!75] (17,216.027497) circle (1.0pt);
\fill[black!75] (18,210.351043) circle (1.0pt);
\fill[black!75] (19,202.497081) circle (1.0pt);
\fill[black!75] (20,192.208627) circle (1.0pt);
\fill[black!75] (21,179.086626) circle (1.0pt);
\fill[gray!7] (21.5,0) rectangle (30.5,280);
\draw[gray!35,densely dotted] (21.5,0)--(21.5,280);
\draw[black!75,line width=0.45pt] plot coordinates {(22,203.176982) (23,202.103448) (24,199.657814) (25,195.830193) (26,190.439526) (27,183.273780) (28,174.066249) (29,162.431730) (30,147.768776)};
\fill[black!75] (22,203.176982) circle (1.0pt);
\fill[black!75] (23,202.103448) circle (1.0pt);
\fill[black!75] (24,199.657814) circle (1.0pt);
\fill[black!75] (25,195.830193) circle (1.0pt);
\fill[black!75] (26,190.439526) circle (1.0pt);
\fill[black!75] (27,183.273780) circle (1.0pt);
\fill[black!75] (28,174.066249) circle (1.0pt);
\fill[black!75] (29,162.431730) circle (1.0pt);
\fill[black!75] (30,147.768776) circle (1.0pt);
\draw[gray!35,densely dotted] (30.5,0)--(30.5,280);
\draw[black!75,line width=0.45pt] plot coordinates {(31,174.329034) (32,174.316829) (33,172.519314) (34,169.285133) (35,164.670204) (36,158.596003) (37,150.874720) (38,141.187570) (39,129.016023) (40,113.477488)};
\fill[black!75] (31,174.329034) circle (1.0pt);
\fill[black!75] (32,174.316829) circle (1.0pt);
\fill[black!75] (33,172.519314) circle (1.0pt);
\fill[black!75] (34,169.285133) circle (1.0pt);
\fill[black!75] (35,164.670204) circle (1.0pt);
\fill[black!75] (36,158.596003) circle (1.0pt);
\fill[black!75] (37,150.874720) circle (1.0pt);
\fill[black!75] (38,141.187570) circle (1.0pt);
\fill[black!75] (39,129.016023) circle (1.0pt);
\fill[black!75] (40,113.477488) circle (1.0pt);
\fill[gray!7] (40.5,0) rectangle (52.5,280);
\draw[gray!35,densely dotted] (40.5,0)--(40.5,280);
\draw[black!75,line width=0.45pt] plot coordinates {(41,141.936077) (42,141.520605) (43,140.107905) (44,137.914576) (45,134.962520) (46,131.189139) (47,126.470163) (48,120.618766) (49,113.361635) (50,104.274515) (51,92.616966) (52,77.083625)};
\fill[black!75] (41,141.936077) circle (1.0pt);
\fill[black!75] (42,141.520605) circle (1.0pt);
\fill[black!75] (43,140.107905) circle (1.0pt);
\fill[black!75] (44,137.914576) circle (1.0pt);
\fill[black!75] (45,134.962520) circle (1.0pt);
\fill[black!75] (46,131.189139) circle (1.0pt);
\fill[black!75] (47,126.470163) circle (1.0pt);
\fill[black!75] (48,120.618766) circle (1.0pt);
\fill[black!75] (49,113.361635) circle (1.0pt);
\fill[black!75] (50,104.274515) circle (1.0pt);
\fill[black!75] (51,92.616966) circle (1.0pt);
\fill[black!75] (52,77.083625) circle (1.0pt);
\draw[gray!35,densely dotted] (52.5,0)--(52.5,280);
\draw[black!75,line width=0.45pt] plot coordinates {(53,83.551671) (54,85.968209) (55,86.940949) (56,86.902326) (57,86.017826) (58,84.353881) (59,81.919195) (60,78.673106) (61,74.515005) (62,69.247649) (63,62.477688) (64,53.314962) (65,39.212368)};
\fill[black!75] (53,83.551671) circle (1.0pt);
\fill[black!75] (54,85.968209) circle (1.0pt);
\fill[black!75] (55,86.940949) circle (1.0pt);
\fill[black!75] (56,86.902326) circle (1.0pt);
\fill[black!75] (57,86.017826) circle (1.0pt);
\fill[black!75] (58,84.353881) circle (1.0pt);
\fill[black!75] (59,81.919195) circle (1.0pt);
\fill[black!75] (60,78.673106) circle (1.0pt);
\fill[black!75] (61,74.515005) circle (1.0pt);
\fill[black!75] (62,69.247649) circle (1.0pt);
\fill[black!75] (63,62.477688) circle (1.0pt);
\fill[black!75] (64,53.314962) circle (1.0pt);
\fill[black!75] (65,39.212368) circle (1.0pt);
\fill[gray!7] (65.5,0) rectangle (80.5,280);
\draw[gray!35,densely dotted] (65.5,0)--(65.5,280);
\draw[black!75,line width=0.45pt] plot coordinates {(66,19.408121) (67,20.660884) (68,21.146392) (69,21.146392) (70,20.771698) (71,20.078551) (72,19.097722) (73,17.844959) (74,16.325133) (75,14.533374) (76,12.453932) (77,10.056037) (78,7.283448) (79,4.025352) (80,0.000000)};
\fill[black!75] (66,19.408121) circle (1.0pt);
\fill[black!75] (67,20.660884) circle (1.0pt);
\fill[black!75] (68,21.146392) circle (1.0pt);
\fill[black!75] (69,21.146392) circle (1.0pt);
\fill[black!75] (70,20.771698) circle (1.0pt);
\fill[black!75] (71,20.078551) circle (1.0pt);
\fill[black!75] (72,19.097722) circle (1.0pt);
\fill[black!75] (73,17.844959) circle (1.0pt);
\fill[black!75] (74,16.325133) circle (1.0pt);
\fill[black!75] (75,14.533374) circle (1.0pt);
\fill[black!75] (76,12.453932) circle (1.0pt);
\fill[black!75] (77,10.056037) circle (1.0pt);
\fill[black!75] (78,7.283448) circle (1.0pt);
\fill[black!75] (79,4.025352) circle (1.0pt);
\fill[black!75] (80,0.000000) circle (1.0pt);
\draw[->] (0,0)--(88,0) node[right]{position};
\draw[->] (0,0)--(0,288) node[above]{$\log|b_{i,j,k}^{(n)}|$};
\draw (20,0)--(20,-3) node[below]{$20$};
\draw (40,0)--(40,-3) node[below]{$40$};
\draw (60,0)--(60,-3) node[below]{$60$};
\draw (80,0)--(80,-3) node[below]{$80$};
\draw (0,0)--(-0.55,0) node[left]{$0$};
\draw (0,80)--(-0.55,80) node[left]{$80$};
\draw (0,160)--(-0.55,160) node[left]{$160$};
\draw (0,240)--(-0.55,240) node[left]{$240$};
\node[anchor=north west] at (58,277) {$n=28$};
\end{scope}
\begin{scope}[yshift=-5.75cm]
\draw[black!75,line width=0.45pt] plot coordinates {(1,271.554926) (2,269.797068)};
\fill[paperred] (1,271.554926) circle (2.3pt);
\fill[black!75] (2,269.797068) circle (1.0pt);
\fill[gray!7] (2.5,0) rectangle (5.5,280);
\draw[gray!35,densely dotted] (2.5,0)--(2.5,280);
\draw[black!75,line width=0.45pt] plot coordinates {(3,267.283721) (4,264.483189) (5,258.719871)};
\fill[black!75] (3,267.283721) circle (1.0pt);
\fill[black!75] (4,264.483189) circle (1.0pt);
\fill[black!75] (5,258.719871) circle (1.0pt);
\draw[gray!35,densely dotted] (5.5,0)--(5.5,280);
\draw[black!75,line width=0.45pt] plot coordinates {(6,261.440989) (7,259.811464) (8,255.933412) (9,249.459862) (10,240.234818)};
\fill[black!75] (6,261.440989) circle (1.0pt);
\fill[black!75] (7,259.811464) circle (1.0pt);
\fill[black!75] (8,255.933412) circle (1.0pt);
\fill[black!75] (9,249.459862) circle (1.0pt);
\fill[black!75] (10,240.234818) circle (1.0pt);
\fill[gray!7] (10.5,0) rectangle (16.5,280);
\draw[gray!35,densely dotted] (10.5,0)--(10.5,280);
\draw[black!75,line width=0.45pt] plot coordinates {(11,249.522862) (12,247.745506) (13,243.477999) (14,236.850496) (15,227.707632) (16,215.790809)};
\fill[black!75] (11,249.522862) circle (1.0pt);
\fill[black!75] (12,247.745506) circle (1.0pt);
\fill[black!75] (13,243.477999) circle (1.0pt);
\fill[black!75] (14,236.850496) circle (1.0pt);
\fill[black!75] (15,227.707632) circle (1.0pt);
\fill[black!75] (16,215.790809) circle (1.0pt);
\draw[gray!35,densely dotted] (16.5,0)--(16.5,280);
\draw[black!75,line width=0.45pt] plot coordinates {(17,235.429594) (18,234.166409) (19,231.318674) (20,226.758317) (21,220.269597) (22,211.628589) (23,200.538810) (24,186.572602)};
\fill[black!75] (17,235.429594) circle (1.0pt);
\fill[black!75] (18,234.166409) circle (1.0pt);
\fill[black!75] (19,231.318674) circle (1.0pt);
\fill[black!75] (20,226.758317) circle (1.0pt);
\fill[black!75] (21,220.269597) circle (1.0pt);
\fill[black!75] (22,211.628589) circle (1.0pt);
\fill[black!75] (23,200.538810) circle (1.0pt);
\fill[black!75] (24,186.572602) circle (1.0pt);
\fill[gray!7] (24.5,0) rectangle (33.5,280);
\draw[gray!35,densely dotted] (24.5,0)--(24.5,280);
\draw[black!75,line width=0.45pt] plot coordinates {(25,212.464066) (26,211.824685) (27,209.215084) (28,204.929786) (29,198.965744) (30,191.183326) (31,181.329531) (32,169.008024) (33,153.592242)};
\fill[black!75] (25,212.464066) circle (1.0pt);
\fill[black!75] (26,211.824685) circle (1.0pt);
\fill[black!75] (27,209.215084) circle (1.0pt);
\fill[black!75] (28,204.929786) circle (1.0pt);
\fill[black!75] (29,198.965744) circle (1.0pt);
\fill[black!75] (30,191.183326) circle (1.0pt);
\fill[black!75] (31,181.329531) circle (1.0pt);
\fill[black!75] (32,169.008024) circle (1.0pt);
\fill[black!75] (33,153.592242) circle (1.0pt);
\draw[gray!35,densely dotted] (33.5,0)--(33.5,280);
\draw[black!75,line width=0.45pt] plot coordinates {(34,186.471355) (35,185.715136) (36,183.816380) (37,180.915270) (38,176.944048) (39,171.760496) (40,165.178929) (41,156.954493) (42,146.735255) (43,133.975841) (44,117.760945)};
\fill[black!75] (34,186.471355) circle (1.0pt);
\fill[black!75] (35,185.715136) circle (1.0pt);
\fill[black!75] (36,183.816380) circle (1.0pt);
\fill[black!75] (37,180.915270) circle (1.0pt);
\fill[black!75] (38,176.944048) circle (1.0pt);
\fill[black!75] (39,171.760496) circle (1.0pt);
\fill[black!75] (40,165.178929) circle (1.0pt);
\fill[black!75] (41,156.954493) circle (1.0pt);
\fill[black!75] (42,146.735255) circle (1.0pt);
\fill[black!75] (43,133.975841) circle (1.0pt);
\fill[black!75] (44,117.760945) circle (1.0pt);
\fill[gray!7] (44.5,0) rectangle (56.5,280);
\draw[gray!35,densely dotted] (44.5,0)--(44.5,280);
\draw[black!75,line width=0.45pt] plot coordinates {(45,144.280111) (46,145.286130) (47,144.711894) (48,142.962349) (49,140.166731) (50,136.342528) (51,131.430554) (52,125.293053) (53,117.685664) (54,108.190316) (55,96.044472) (56,79.907548)};
\fill[black!75] (45,144.280111) circle (1.0pt);
\fill[black!75] (46,145.286130) circle (1.0pt);
\fill[black!75] (47,144.711894) circle (1.0pt);
\fill[black!75] (48,142.962349) circle (1.0pt);
\fill[black!75] (49,140.166731) circle (1.0pt);
\fill[black!75] (50,136.342528) circle (1.0pt);
\fill[black!75] (51,131.430554) circle (1.0pt);
\fill[black!75] (52,125.293053) circle (1.0pt);
\fill[black!75] (53,117.685664) circle (1.0pt);
\fill[black!75] (54,108.190316) circle (1.0pt);
\fill[black!75] (55,96.044472) circle (1.0pt);
\fill[black!75] (56,79.907548) circle (1.0pt);
\draw[gray!35,densely dotted] (56.5,0)--(56.5,280);
\draw[black!75,line width=0.45pt] plot coordinates {(57,97.651579) (58,97.839631) (59,97.169755) (60,95.906929) (61,94.140121) (62,91.896384) (63,89.166322) (64,85.908348) (65,82.041726) (66,77.426291) (67,71.816222) (68,64.749649) (69,55.242209) (70,40.616362)};
\fill[black!75] (57,97.651579) circle (1.0pt);
\fill[black!75] (58,97.839631) circle (1.0pt);
\fill[black!75] (59,97.169755) circle (1.0pt);
\fill[black!75] (60,95.906929) circle (1.0pt);
\fill[black!75] (61,94.140121) circle (1.0pt);
\fill[black!75] (62,91.896384) circle (1.0pt);
\fill[black!75] (63,89.166322) circle (1.0pt);
\fill[black!75] (64,85.908348) circle (1.0pt);
\fill[black!75] (65,82.041726) circle (1.0pt);
\fill[black!75] (66,77.426291) circle (1.0pt);
\fill[black!75] (67,71.816222) circle (1.0pt);
\fill[black!75] (68,64.749649) circle (1.0pt);
\fill[black!75] (69,55.242209) circle (1.0pt);
\fill[black!75] (70,40.616362) circle (1.0pt);
\draw[gray!35,densely dotted] (70.5,0)--(70.5,280);
\fill[black!75] (85,0.000000) circle (1.0pt);
\draw[->] (0,0)--(88,0) node[right]{position};
\draw[->] (0,0)--(0,288) node[above]{$\log|b_{i,j,k}^{(n)}|$};
\draw (20,0)--(20,-3) node[below]{$20$};
\draw (40,0)--(40,-3) node[below]{$40$};
\draw (60,0)--(60,-3) node[below]{$60$};
\draw (80,0)--(80,-3) node[below]{$80$};
\draw (0,0)--(-0.55,0) node[left]{$0$};
\draw (0,80)--(-0.55,80) node[left]{$80$};
\draw (0,160)--(-0.55,160) node[left]{$160$};
\draw (0,240)--(-0.55,240) node[left]{$240$};
\node[anchor=north west] at (58,277) {$n=29$};
\end{scope}
\end{tikzpicture}
\caption{Logarithms of the absolute elementary symmetric coefficients
$b_{i,j,k}^{(n)}$ for $n=28$ and $n=29$. Horizontal positions number all
admissible monomials in decreasing lexicographic order of $(k,j,i)$.
Each connected piece is one fixed-$k$ row; dotted lines separate successive rows.
The first point is marked in red. Zero coefficients are omitted;
for $n=29$ they occupy positions $71$--$84$. The isolated final point
is the coefficient of $e_1^{29}$. The plotted coordinates were
computed from the exact integer coefficients.}
\label{fig:log-arcs}
\end{figure}
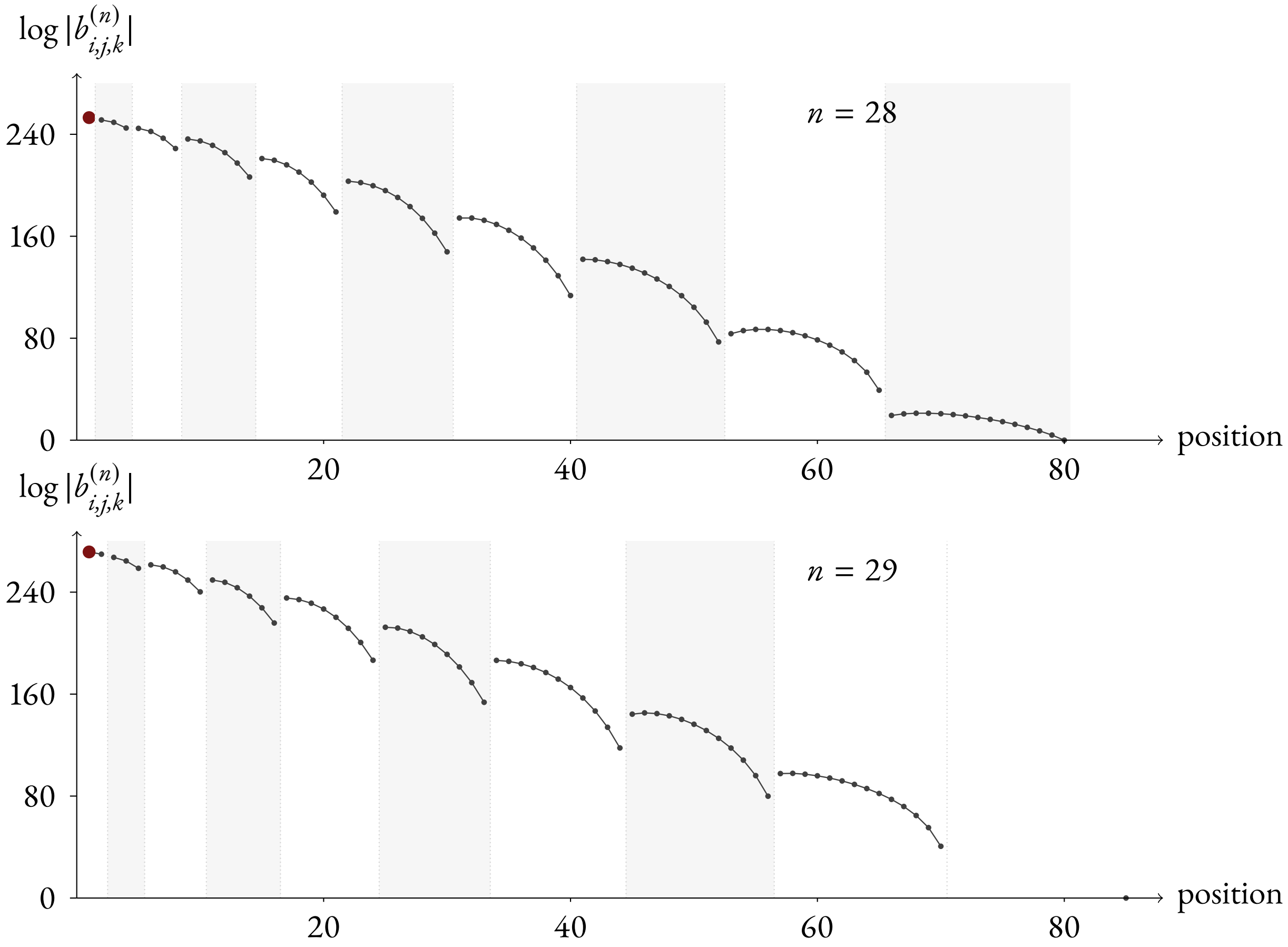

The same log-concavity inequalities explain the arcs seen when
$\log|b_{i,j,k}^{(n)}|$ is plotted in decreasing lexicographic order
of $(k,j,i)$. Each fixed-$k$ block is a reversed coefficient row.
For a block of nonzero coefficients, its logarithmic heights have
strictly decreasing consecutive slopes
whenever there are at least three points, by
Proposition~\ref{prop:logarithmic-arcs}. We give the exact block
indices and a quantitative curvature inequality in
Section~\ref{sec:log-arcs}. Concavity is asserted within each block;
it need not hold across the joins between blocks.
Figure~\ref{fig:log-arcs} shows these coefficient arcs for $n=28$ and $n=29$.

In the elementary symmetric basis, the maximum obeys a different
and stronger statement. Define
\[
 \mathfrak m_n=
 \begin{cases}
 e_3^m,&n=3m,\\
 e_1e_3^m,&n=3m+1,\\
 e_2e_3^m,&n=3m+2.
 \end{cases}
\]
By Theorem~\ref{thm:max-first}, for every $n\ge1$ its coefficient satisfies
\[
 \sum_{\substack{i+2j+3k=n\\e_1^ie_2^je_3^k\ne\mathfrak m_n}}
      |b_{i,j,k}^{(n)}|
 <|[\mathfrak m_n]P_n|.
\]
Thus the first coefficient in the reversed ordering is the unique
maximum in absolute value. Proposition~\ref{prop:coefficient-peak-growth}
relates the asymptotic height of this peak to the free energy of
the honeycomb dimer model.

The required dimer results are due to Kenyon, Okounkov, and Sheffield
\cite{KOS2006}, Kenyon and Okounkov \cite{KO2006}, and the subsequent
inverse constructions for arbitrary Newton polygons
\cite{GoncharovKenyon2013,BoutillierCimasoniDeTiliere2023}.
We use Ibeas Mart\'in's full-support theorem
\cite{Ibeas2012} to pass from the Newton polygon to strict coefficient
nonvanishing, and the spin-structure interpretation of
Cimasoni and Reshetikhin \cite{CimasoniReshetikhin2007} to formulate
the signs intrinsically. The recent preprint of Jadav \cite{Jadav2026} states
the same sign and nonvanishing laws for the elementary symmetric
coefficients in even orders, together with
simple real-rootedness in a specified range of interior rows.
The geometric argument here is independent and covers every order
and every row, with multiplicities.
The coefficient-row theorem also gives numerical P\'olya-frequency
sequences for toroidal dimers, as stated in Corollary~\ref{cor:lattice-pf};
coefficientwise total positivity for
cylindrical dimers is proved in \cite[Theorem 1.1]{Pylyavskyy2026}.

Section~\ref{sec:groups-dimers} describes the $n$-valued law and its
uniform honeycomb model. Section~\ref{sec:harnack-background}
collects the Harnack and dimer results used in the proofs.
Section~\ref{sec:coefficient-rows} proves the Gaussian preservation
and coefficient-row theorems and applies them to resultants with
separated real roots.
Section~\ref{sec:group-harnack} establishes the Harnack property in
symmetric coordinates, and Section~\ref{sec:symmetric-coefficients}
derives the coefficient laws in both bases, including the balanced
maximum in the original basis.
Section~\ref{sec:log-arcs} describes the logarithmic coefficient arcs.
Section~\ref{sec:maximal-coefficient} proves strict dominance of the first
coefficient and determines the asymptotic height of the peak.

\paragraph{Acknowledgements.}
We thank Victor~M.~Buchstaber, Fedor~Yu.~Popelenskii, and
Vladimir~N.~Rubtsov for inspiring and useful conversations.
We are especially grateful to Atharv Jadav for bringing his preprint
\cite{Jadav2026} to our attention.

The study has been funded
within the framework of the HSE University Basic Research Program
(\mbox{HSE-BR-2025-060}).

\section{\texorpdfstring{$\boldsymbol{n}$}{n}-Valued Groups and Honeycomb Dimers}
\label{sec:groups-dimers}

\subsection{The coset construction}

An $n$-valued multiplication on a set $X$ is a map
$X\times X\to\Sym^nX$, where an element of $\Sym^nX$ is an unordered
$n$-tuple with multiplicities. Associativity means equality of the
two resulting $n^2$-tuples; a strong unit $0$ satisfies
$0*x=x*0=[x,\ldots,x]$. An inverse has the usual incidence property
$0\in x*\inv(x)$ and $0\in\inv(x)*x$.
For the general definitions and the coset construction, see
\cite[\S\S 2, 5--6]{Buc06} and
\cite[\S 2]{BuchstaberKornev2026}.

Let $\zeta$ be a primitive $n$th root of unity. Apply the coset
construction to the additive group $(\mathbb C,+)$ and its
automorphism subgroup
$\{\alpha\mapsto\zeta^j\alpha:0\le j<n\}$.
The coordinate $x=\alpha^n$ identifies the orbit space with
$\mathbb C$. The resulting coset $n$-valued group $\G_n$ has
multiplication
\begin{equation}\label{eq:elementary-group-law}
 x*y=\bigl[(\alpha+\zeta^j\beta)^n:0\le j<n\bigr],
 \qquad \alpha^n=x,\quad\beta^n=y.
\end{equation}
This multiset is independent of the choices of $\alpha$ and $\beta$.
The unit is $0$, and $\inv(x)=(-1)^nx$.
We now regard $x,y,z$ as independent indeterminates and take
$\alpha,\beta$ in an algebraic extension with $\alpha^n=x$ and
$\beta^n=y$.
We use the symmetric normalization
\begin{equation}\label{eq:symmetric-product}
 p_n(x,y,z)=\prod_{j=0}^{n-1}
 \bigl(z-(-1)^n(\alpha+\zeta^j\beta)^n\bigr).
\end{equation}
Equivalently, with $\gamma^n=z$,
\begin{equation}\label{eq:norm-product}
 p_n(x,y,z)=\prod_{r,s=0}^{n-1}
 (\gamma+\zeta^r\alpha+\zeta^s\beta).
\end{equation}
These formulas define the same symmetric homogeneous polynomial
$p_n\in\mathbb Z[x,y,z]$ of degree $n$, irreducible over $\mathbb C$;
see \cite[\S\S 7--8, especially Proposition 18, Theorem 15 and the
corollary to Theorem 15]{BuchstaberKornev2026}.
The polynomial written directly from the multiplication law is
\begin{equation}\label{eq:multiplication-convention}
 \widetilde p_n(z;x,y)
 =\prod_{j=0}^{n-1}\bigl[z-(\alpha+\zeta^j\beta)^n\bigr]
 =p_n((-1)^nx,(-1)^ny,z).
\end{equation}
The $n$-valued law on $\mathbb C$ is encoded by the polynomial equation
\[
 x*y=\bigl[z\mid\widetilde p_n(z;x,y)=0\bigr],
\]
where roots are counted with multiplicity. For odd $n$, the
change of signs in the symmetric normalization records the inverse.

The zero set has the useful description
\begin{equation}\label{eq:power-triangle}
 p_n(x,y,z)=0
 \quad\Longleftrightarrow\quad
 (x,y,z)=(r_1^n,r_2^n,r_3^n)
 \text{ for some }r_1+r_2+r_3=0.
\end{equation}
Thus the projective curve of the $n$-valued law is the image of a line under the
coordinatewise $n$th-power map. We shall also use its quotient by
permutations of the three coordinates.

\subsection{Bipartite dimers on a torus}
\label{subsec:dimer-definitions}

Fix a finite bipartite graph $G=(W\sqcup B,E)$ embedded in an
oriented torus $\Sigma$, with $|W|=|B|$. The vertices in $W$ are
white and those in $B$ are black; every edge joins opposite colours.
We use a cellular embedding: each component of $\Sigma\setminus G$
is a disk, called a \emph{face of the embedded graph}.
Its boundary is a closed walk in $G$, with edges counted with
multiplicity.

Assign a positive weight $t_e$ to each edge $e\in E$.
A \emph{perfect matching} is a subset $D\subset E$ meeting every
vertex in exactly one edge. Such a matching is also called a
\emph{dimer configuration}, and its chosen edges are \emph{dimers}.
The terminology comes from models of molecular adsorption, in which
a dimer represents a diatomic molecule occupying two neighbouring
lattice sites \cite[\S~1.1]{BoutillierDeTiliere2009}.
Assume that at least one perfect matching exists. For each matching $D$, put
\[
 \operatorname{wt}(D)=\prod_{e\in D}t_e.
\]
The associated \emph{dimer model} assigns probabilities proportional to
$\operatorname{wt}(D)$ to the perfect matchings of $G$.

Choose a reference matching $D_0$. Orient every edge from white to
black and regard a matching as the sum of its oriented edges.
Every matching has boundary
$\partial D=\sum_{b\in B}b-\sum_{w\in W}w$.
Thus $\partial D=\partial D_0$ and $D-D_0$ is a cycle.
Its homology class
\begin{equation}\label{eq:matching-flux}
 h(D)=[D-D_0]\in H_1(\Sigma;\mathbb Z)
\end{equation}
is the \emph{flux relative to $D_0$}. It records the total winding
of these difference cycles around the torus.

A \emph{Kasteleyn signing} assigns $\kappa_e\in\{1,-1\}$ so that
for every face $f$ whose boundary walk has length $2r$,
\[
 \prod_{e\in\partial f}\kappa_e=(-1)^{r+1}.
\]
The product also counts repeated boundary edges with multiplicity.
For a hexagonal face it is $+1$, whereas for a square face it is $-1$.
This condition concerns the faces of $G$, independently of $D,D_0$.
Such a signing exists because $|W|+|B|$ is even;
see \cite[Theorem~1]{CimasoniReshetikhin2007}.

Choose two oriented simple closed curves $\gamma_x,\gamma_y$ on
$\Sigma$ that meet once, avoid the vertices of $G$, and cross its
edges transversely. We call them \emph{seams}. Signed intersection
with these curves identifies $H_1(\Sigma;\mathbb Z)$ with
$\mathbb Z^2$. For an edge oriented from white to black, put
\[
 m_e=I(e,\gamma_x),\qquad n_e=I(e,\gamma_y),
\]
where $I$ counts crossings with sign: a crossing is positive when
the ordered tangent directions of the edge and seam give the
orientation of $\Sigma$. If $e$ crosses neither seam, then
\mbox{$m_e=n_e=0$}.

The \emph{magnetically twisted Kasteleyn matrix} has rows indexed
by $w\in W$, columns indexed by $b\in B$, and entries
\begin{equation}\label{eq:twisted-kasteleyn-matrix}
 K_{wb}(x,y)=\sum_{\substack{e\in E\\e:w\leftrightarrow b}}
 \kappa_e t_ex^{m_e}y^{n_e}.
\end{equation}
Here $x,y$ are Laurent variables recording seam crossings;
positive numerical values reweight the edges according to these
crossings. Parallel edges contribute separate summands.
This construction is given in \cite[\S~3.1.3]{KOS2006};
the entrywise formula also appears in
\cite[\S~2.2]{GeorgeInchiostro2024}, with the opposite
orientation convention for edges.

The determinant is the \emph{spectral polynomial}.
A matching $D$ contributes the term
\[
 \varepsilon(D)\operatorname{wt}(D)
 x^{\eta_1(D)}y^{\eta_2(D)},\qquad
 (\eta_1(D),\eta_2(D))=\sum_{e\in D}(m_e,n_e),
\]
where $\varepsilon(D)\in\{1,-1\}$ includes the permutation sign
in the determinant and the product of the Kasteleyn signs.
The pair $\eta(D)$ is the exponent vector of this monomial.
Intersection numbers are additive on cycles, so in the seam
coordinates the class $[D-D_0]$ has coordinates
$h(D)=\eta(D)-\eta(D_0)$.
Multiplication by $x^{-\eta_1(D_0)}y^{-\eta_2(D_0)}$ therefore
changes the monomial for $D$ to $x^{h_1(D)}y^{h_2(D)}$.
The \emph{matching polygon} is
\[
 \Delta_G=\conv\{h(D):D\text{ is a perfect matching of }G\}
 \subset H_1(\Sigma;\mathbb R).
\]
Terms at a fixed flux have a common sign, so each nonzero coefficient
is a signed sum of positive matching weights
\cite[Proposition~3.1]{KOS2006}.
Consequently $\Delta_G$ is the Newton polygon of this normalized
determinant. Changing $D_0$ translates the polygon.
Section~\ref{subsec:intrinsic-signs} describes that sign intrinsically.

\subsection{The uniform honeycomb model for $\boldsymbol{p_n}$}
\label{subsec:uniform-honeycomb}

The $n$-valued law $p_n$ in the original variables has a direct dimer
interpretation. Let $C_n(x)$ be the cyclic companion matrix of
$t^n-x$, with entries $(C_n)_{i,i+1}=1$ for $0\le i<n-1$ and
$(C_n)_{n-1,0}=x$; for $n=1$ set $C_1(x)=(x)$. Put
\begin{equation}\label{eq:honeycomb-matrix}
 K_n(x,y)=I_{n^2}+C_n(x)\otimes I_n+I_n\otimes C_n(y).
\end{equation}
Here $I_n$ is the identity matrix and $\otimes$ denotes the
Kronecker product. The graph of $K_n$ has two disjoint vertex sets
$W_n=\{w_{i,j}\}$ and $B_n=\{b_{i,j}\}$, each indexed by
$(\mathbb Z/n\mathbb Z)^2$. In particular, $w_{i,j}$ and $b_{i,j}$
are different vertices. The three edges from $w_{i,j}$ lead to
$b_{i,j}$, $b_{i+1,j}$, and $b_{i,j+1}$.
All underlying edge weights $t_e$ are $1$. With representatives
$0\le i,j<n$, the second edge has magnetic factor $x$ when $i=n-1$,
and the third has factor $y$ when $j=n-1$; all other factors are $1$.
These factors record passage across the seams where the indices
wrap modulo $n$. This is the $n\times n$ toroidal honeycomb graph. The all-plus
signing is a Kasteleyn signing, since each face is a hexagon.
For the smallest quotients parallel edges are retained.

Diagonalizing the two cyclic companions over a splitting field gives
\begin{align}
 \det K_n(x,y)
 &=\prod_{r,s=0}^{n-1}
       (1+\zeta^r x^{1/n}+\zeta^sy^{1/n})\notag\\*
 &=p_n(x,y,1).
 \label{eq:group-honeycomb}
\end{align}
This identifies the product formula for the $n$-valued law in
\cite[equation~(7.3)]{BuchstaberKornev2026}
with the uniform honeycomb spectral polynomial in
\cite[equation~(3.6)]{KO2006}.
The identity holds as a polynomial identity, so the temporary choice
of roots in its derivation is immaterial. For $n=1$, the graph has
one vertex of each colour and three edges, and $K_1=1+x+y$.
Its three matchings are the individual edges; relative to the
edge contributing $1$, their fluxes are $(0,0),(1,0),(0,1)$.

The vertex monomials $1,x^n,y^n$ all have coefficient $1$, so the Newton
polygon of $p_n(x,y,1)$ is the full degree-$n$ triangle. We derive
its coefficient laws in Section~\ref{subsec:original-coefficients}.
The symmetric-coordinate equation $F_n(u,v)=P_n(1,u,v)$ requires
its own Harnack argument in Theorem~\ref{thm:symmetric-harnack}:
the elementary symmetric quotient is not a monomial change of
torus coordinates.

\section{Harnack Curves and Dimer Coefficients}
\label{sec:harnack-background}

\subsection{The Harnack condition}
\label{subsec:harnack-definition}

For a Laurent polynomial
$F(x,y)=\sum_{m\in\mathbb Z^2}a_mx^{m_1}y^{m_2}$, its
\emph{support} is $\supp F=\{m:a_m\ne0\}$ and its
\emph{Newton polygon} is $\Delta(F)=\conv(\supp F)$.
We work over $\mathbb R$ and write
\[
 C^\circ=\{(x,y)\in(\mathbb C^*)^2:F(x,y)=0\},\qquad
 \Log(x,y)=(\log|x|,\log|y|),
\]
where $\mathbb C^*=\mathbb C\setminus\{0\}$.

\begin{definition}[Real Harnack polynomial]\label{def:harnack}
Let $F\in\mathbb R[x^{\pm1},y^{\pm1}]$ be reduced, meaning that
its factorization over $\mathbb C$ has no repeated irreducible factors,
and suppose that $\Delta(F)$ has positive area. We call $F$ a
\emph{real Harnack polynomial} if
\begin{equation}\label{eq:harnack-fibres}
 \#\{(x,y)\in C^\circ:|x|=r,\ |y|=s\}\le2
 \qquad\text{for every }r,s>0.
\end{equation}
Its zero set $C^\circ$ is called a \emph{simple Harnack curve}.
\end{definition}

The cardinality in \eqref{eq:harnack-fibres} counts distinct complex
points of the curve, without multiplicity. In particular, a singular
point counts once. The condition is imposed on every logarithmic
fibre, including exceptional fibres, and on the curve itself rather
than its normalization. Multiplying $F$ by a nonzero real constant
or a Laurent monomial does not change this condition. Reducedness
excludes powers of a defining equation; see the example in
Remark~\ref{rem:reduced-equations}.

This definition includes the nodes and boundary contacts described
below. It is the characterization of
\cite[Theorem~1]{MR01}, in the boundary convention of
\cite[Definitions~2.1--2.2 and Proposition~2.5]{Olarte21}.
We use ``Harnack'' and ``simple Harnack'' with this same meaning.

To relate this condition to the topology of the compactified curve,
let $\Delta=\Delta(F)$, and let $X_\Delta$ be the normal projective
toric surface determined by its normal fan. Its dense open torus is
$(\mathbb C^*)^2$; its \emph{toric boundary} is the complement
\[
 \partial_{\mathrm{tor}}X_\Delta
 =X_\Delta\setminus(\mathbb C^*)^2
 =\mathcal D_1\cup\cdots\cup\mathcal D_N.
\]
This is an algebraic divisor, not the boundary of a manifold with boundary.
Here $\mathcal D_i$ corresponds to an edge $E_i$ of $\Delta$, with
the edges listed in cyclic order. This algebraic torus is distinct
from the compact topological torus $\Sigma$ carrying the dimer graph.
Let $C\subset X_\Delta$ be the closure of $C^\circ$, and put
\[
 \ell_i=\#(E_i\cap\mathbb Z^2)-1,\qquad
 g_\Delta=\#(\operatorname{int}\Delta\cap\mathbb Z^2).
\]
The curve $C$ avoids the toric fixed points: in the chart of a vertex
$v=(v_1,v_2)$, the function $x^{-v_1}y^{-v_2}F$ extends regularly
and has value $a_v\ne0$ at the corresponding fixed point.
It has arithmetic genus $g_\Delta$, and
$C\cdot\mathcal D_i=\ell_i$, with intersections counted with
multiplicity.

If $C$ is smooth and transverse to the toric boundary, the following
three conditions, taken together, are equivalent to
Definition~\ref{def:harnack}:
\begin{enumerate}[label=\textup{(\roman*)}]
\item $C(\mathbb R)$ has exactly $g_\Delta+1$ connected components.
\item All intersections with the toric boundary are real and lie on
one component $O\subset C(\mathbb R)$.
\item There are pairwise disjoint closed arcs $I_1,\ldots,I_N\subset O$
occurring in this cyclic order, after a choice of orientation of $O$,
such that $C\cap\mathcal D_i\subset I_i$. This intersection consists
of $\ell_i$ distinct points.
\end{enumerate}
The other $g_\Delta$ components are circles contained in
$(\mathbb R^*)^2$, called \emph{ovals}. This is the topological
description in \cite{Mikhalkin2000} and
\cite[Definition~2.1]{Olarte21}.

A Harnack curve is irreducible, and its only possible singularities are ordinary
solitary real nodes in $(\mathbb R^*)^2$: in suitable local real
analytic coordinates the equation is, up to a nonvanishing factor,
$u^2+v^2=0$. The two complex branches are exchanged by conjugation;
the local real locus consists of one point. Replacing that point
by $u^2+v^2=\varepsilon$, $\varepsilon>0$, replaces it by an oval.
If there are $\delta$ nodes, the normalization has genus
$g_\Delta-\delta$ and $g_\Delta-\delta+1$ real components.
See \cite[Theorem~1 and Lemmas~3 and~6]{MR01} and
\cite[Definition~2.2]{Olarte21}.

The compactified curve is smooth along the toric boundary, but
its boundary intersections may have higher multiplicity. Precisely,
if $p\in C\cap\mathcal D_i$, the divisor $\mathcal D_i$ is locally
$u=0$, and $\tau$ is a local parameter on $C$ with $\tau(p)=0$,
the intersection multiplicity is
\[
 I_p(C,\mathcal D_i)=\operatorname{ord}_{\tau=0}u(\tau).
\]
For example, $u(\tau)=c\tau^m+O(\tau^{m+1})$, with $c\ne0$,
gives multiplicity $m$. The case $m=1$ is transverse and $m>1$
is a tangency. All boundary points remain real and occur in the
same cyclic edge groups; their multiplicities in each group sum
to $\ell_i$ \cite[Definitions~2.1--2.2]{Olarte21}.

For an example used later, consider $F_4(u,v)=(1-4u)^2-128v$.
For fixed $|u|=r$ and $|v|=s$, its equation gives
\[
 |u|=r,\qquad
 \left|u-\frac14\right|=\frac{\sqrt{128s}}4.
\]
These two circles have distinct centres and at most two common
points, and each $u$ determines a unique $v$. Thus
\eqref{eq:harnack-fibres} holds. At $(1/4,0)$ the curve is smooth
since $\partial F_4/\partial v=-128$. The local parameter
$\tau=u-1/4$ gives $v=\tau^2/8$, so the intersection with $v=0$
has multiplicity two. Remark~\ref{rem:group-boundary-tangency}
gives the contact order for every even $n$.

The \emph{amoeba} is $\mathcal A_F=\Log(C^\circ)\subset\mathbb R^2$.
For a reduced real equation with a two-dimensional Newton polygon,
Definition~\ref{def:harnack} is equivalent to
\begin{equation}\label{eq:maximal-amoeba-area}
 \operatorname{Area}\mathcal A_F
 =\pi^2\operatorname{Area}\Delta(F).
\end{equation}
Here area is Euclidean area, with a fundamental lattice square of
area one \cite[Theorem~1]{MR01}.

We also use closure and smoothing with a fixed Newton polygon.
If $F_\nu\to F$ coefficientwise, all $F_\nu$ are Harnack with the
same two-dimensional Newton polygon $\Delta$, and
$\Delta(F)=\Delta$, then $F$ is again a reduced Harnack polynomial
\cite[\S 5.2]{KOS2006}; see also
\cite[proof of Lemma 5.9]{Olarte21}.
Conversely, every Harnack polynomial with polygon $\Delta$ is a
coefficient limit of smooth Harnack polynomials transverse to the
toric boundary, with that same polygon. This follows from
\cite[Theorem~4.3 and the discussion following Theorem~1]{Olarte21},
after choosing normalized defining equations. These are properties
of the class in Definition~\ref{def:harnack}; no separate convention
for its degenerations is needed.

\subsection{Spectral curves and the inverse construction}
\label{subsec:inverse-construction}

The spectral curve of a positive bipartite dimer model on the torus,
with a two-dimensional Newton polygon, is Harnack
\cite[Theorem 5.1]{KOS2006}.
The converse is the inverse spectral theorem: a simple Harnack curve
can be realized by such a model, up to real coordinate rescaling and
multiplication of its equation by a nonzero scalar and a monomial.
The triangular case is \cite[Theorem 3]{KO2006}; for arbitrary
Newton polygons see \cite[\S 7.3]{GoncharovKenyon2013} and the
explicit construction in
\cite[Theorem 49]{BoutillierCimasoniDeTiliere2023}.

We need the inverse construction for rational curves and for
nontransverse boundary intersections. It is performed on the
normalization. A boundary point of contact order $d$ contributes
$d$ copies of its parameter to the boundary data.
Coincident parameters are permitted for train tracks with the same
oriented homology class; parameters associated with different
classes are distinct. The associated quadrangulation is formed by
joining each face centre of the dimer graph to its incident vertices.
A train track is a maximal path crossing successive quadrilaterals
through opposite sides, oriented with white vertices on its left
and black vertices on its right.
These permitted coincidences preserve positivity of the edge
weights \cite[\S\S~3.1, 4.1 and proof of Theorem~49]
{BoutillierCimasoniDeTiliere2023}.
For rational curves, we use the genus-zero limit described in
\cite[\S~8.1]{BoutillierCimasoniDeTiliereElliptic2023}.

\subsection{Flux, spin structures, and saturated support}
\label{subsec:intrinsic-signs}

Let $F(x,y)$ be a real Harnack polynomial. We want to prove that
every lattice point of its Newton polygon has a nonzero coefficient
and to describe the coefficient signs by a quadratic function modulo
$2$. These are the two laws used in
Section~\ref{sec:symmetric-coefficients}. We first prove them for a
dimer spectral polynomial; the inverse construction of
Section~\ref{subsec:inverse-construction} will then give the general case.

First suppose that $F$ comes from the data of
Section~\ref{subsec:dimer-definitions}: a bipartite graph $G$ cellularly
embedded in an oriented torus $\Sigma$, positive edge weights $t_e$,
and a Kasteleyn signing $\kappa_e$. Choose seams and a reference
perfect matching $D_0$. The seams determine the matrix
\eqref{eq:twisted-kasteleyn-matrix}, and
\[
 F(x,y)=\det K(x,y)=\sum_{i,j}a_{i,j}x^iy^j.
\]
In the fully expanded determinant, each matching contributes one term. We now describe
its exponent intrinsically, so that the sign law will not depend
on the choice of seams.

Using the cellular chains of $G$ and its disk faces, put
\begin{equation}\label{eq:affine-exponent-lattice}
 A=\{c\in C_1(\Sigma;\mathbb Z):\partial_1c=\partial_1D_0\}
       \big/\partial_2C_2(\Sigma;\mathbb Z).
\end{equation}
Thus representatives are integral edge chains, identified modulo
face boundaries. Write $m(D)=[D]_A$, $m_0=[D_0]_A$, and
$M=H_1(\Sigma;\mathbb Z)$. Since $c-D_0$ is a cycle, subtraction
of $m_0$ identifies $A$ with $M$ and gives
$m(D)-m_0=[D-D_0]$.

The seam sums vanish on face boundaries and identify $M$ with
$\mathbb Z^2$, so they give an affine bijection
\[
 \eta:A\to\mathbb Z^2,
 \qquad
 \eta(m(D))=\sum_{e\in D}(m_e,n_e).
\]
We now index the coefficients of $F$ by $A$. For each $m\in A$,
define
\[
 a_m:=a_{\eta_1(m),\eta_2(m)}
      =[x^{\eta_1(m)}y^{\eta_2(m)}]F.
\]
Here $[x^iy^j]F$ denotes the coefficient of $x^iy^j$ in $F$,
taken to be zero if the monomial is absent. We view $\Delta(F)$
in the affine plane
$A_{\mathbb R}=m_0+H_1(\Sigma;\mathbb R)$.

Let $\omega$ be the intersection form on $M/2M$; in any integral
basis it is $\omega((i,j),(i',j'))=ij'-ji'\pmod2$.
The Kasteleyn signing and $D_0$ determine a quadratic refinement
$q:M/2M\to\mathbb F_2$, where $\mathbb F_2=\mathbb Z/2\mathbb Z$:
\begin{equation}\label{eq:quadratic-refinement}
 q(u+v)=q(u)+q(v)+\omega(u,v).
\end{equation}
The refinement $q$ represents a spin structure on the ambient
torus $\Sigma$ carrying $G$; see
\cite[Theorem~3 and Corollary~3]{CimasoniReshetikhin2007}.
For $u,v\in M/2M$ with $\omega(u,v)=1$, the Arf invariant of $q$ is
$\operatorname{Arf}(q)=q(u)q(v)\in\mathbb F_2$.
Cimasoni--Reshetikhin use the signs $(-1)^{\operatorname{Arf}(q)}$,
together with the reference-matching signs, to express the dimer
partition function as a sum of Kasteleyn Pfaffians
\cite[Theorem~5]{CimasoniReshetikhin2007}.
The connection with the coefficients is the following identity
for the determinant-term signs $\varepsilon(D)$ of
Section~\ref{subsec:dimer-definitions}:
\[
 \varepsilon(D)=\varepsilon(D_0)
       (-1)^{q(\overline{h(D)})}.
\]
Here the bar denotes reduction modulo $2M$. This is the bipartite
specialization of the sign identity in the proof of
\cite[Theorem~4]{CimasoniReshetikhin2007}.
Since $m(D)=m_0+h(D)$, grouping determinant terms with the same
flux gives
\begin{equation}\label{eq:flux-partition-function}
 a_{m_0+h}=\varepsilon(-1)^{q(\bar h)}
       \sum_{D:\,h(D)=h}\operatorname{wt}(D),
 \qquad h\in M,
\end{equation}
where $\varepsilon=\varepsilon(D_0)$.
Every summand is positive, so $a_{m_0+h}\ne0$ precisely when
a perfect matching with flux $h$ exists.

For the matching polygon $\Delta_G$ of
Section~\ref{subsec:dimer-definitions}, Ibeas Mart\'in's theorem
states that
\[
 \{h(D):D\text{ is a perfect matching of }G\}
       =\Delta_G\cap M.
\]
In other words, for every integral homology class $h\in\Delta_G$
there is a perfect matching $D$ with $[D-D_0]=h$; see
\cite[Theorem~10]{Ibeas2012}. Taking convex hulls in
$m(D)=m_0+h(D)$ gives $\Delta(F)=m_0+\Delta_G$.
Thus every lattice point of $\Delta(F)$ has a nonzero coefficient,
with sign given by \eqref{eq:flux-partition-function}.
With unit edge weights, $|a_m|$ counts the matchings at exponent $m$.

For a general Harnack polynomial, apply the inverse spectral theorem
\cite[\S~7.3]{GoncharovKenyon2013} and its explicit construction
\cite[Theorem~49]{BoutillierCimasoniDeTiliere2023}, with the
genus-zero and boundary cases described in
Section~\ref{subsec:inverse-construction}. Comparing reduced Laurent
equations gives
\[
 F(x,y)=\rho x^ry^s\det K(\lambda x,\mu y),
\]
where $r,s\in\mathbb Z$ and $\rho,\lambda,\mu\in\mathbb R^*$.
If $\widetilde a_{i,j}=[x^iy^j]\det K(x,y)$, then
\[
 a_{i+r,j+s}=\rho\lambda^i\mu^j\widetilde a_{i,j}.
\]
Thus support translates by $(r,s)$, while the sign exponent changes
only by affine linear terms modulo $2$. Saturated support and the
quadratic polarization are preserved, so the same conclusions hold
for the original polynomial.

The sign exponent is an affine quadratic function on $A/2M$,
where exponents differing by an element of $2M$ are identified.
In an integral basis $\xi_1,\xi_2$ of $M$, the refinement identity gives
\[
 q(i\bar\xi_1+j\bar\xi_2)
 =ij+i\,q(\bar\xi_1)+j\,q(\bar\xi_2),
 \qquad i,j\in\mathbb F_2.
\]
This yields the coordinate sign formula below after translating the
origin and including the overall sign. Applying
\eqref{eq:quadratic-refinement} twice gives the parallelogram identity.

These laws concern the chosen toric coordinates. For example,
$x=u$, $y=v+u^3$ changes $1+x+y$ into $1+u+u^3+v$.
The affine plane curves in $\mathbb C^2$ are isomorphic, but the
second Newton polygon has a missing lattice point at $u^2$.

The preceding argument gives the following result.

\begin{theorem}[Saturated support and quadratic signs]
\label{thm:harnack-support-sign}
Let $F$ be a real Harnack polynomial, with affine exponent lattice
$A$, difference lattice $M$, and coefficients $a_m$ indexed by
$m\in A$. For any $m_0\in\supp F$, there is a quadratic refinement
$q:M/2M\to\mathbb F_2$ of the alternating form $\omega$ such that
\begin{equation}\label{eq:harnack-support-sign}
 \supp F=\Delta(F)\cap A,
 \qquad
 \sgn a_m=\varepsilon(-1)^{q(\overline{m-m_0})},
 \quad \varepsilon=\sgn a_{m_0},
\end{equation}
where the sign formula holds for $m\in\Delta(F)\cap A$.
In integral exponent coordinates,
\begin{equation}\label{eq:dimer-quadratic-sign}
 \sgn a_{i,j}=(-1)^{ij+\alpha i+\beta j+\nu},
 \qquad \alpha,\beta,\nu\in\{0,1\},\quad a_{i,j}\ne0.
\end{equation}
For $u,v\in M$, whenever $m,m+u,m+v,m+u+v$ are supported exponents,
\begin{equation}\label{eq:parallelogram-sign}
 \sgn\!\left(a_m a_{m+u}a_{m+v}a_{m+u+v}\right)
 =(-1)^{\omega(\bar u,\bar v)}.
\end{equation}
Thus the product of the four signs is negative exactly when the
lattice parallelogram has odd area.
\end{theorem}

\section{Real-Rooted Coefficient Rows}
\label{sec:coefficient-rows}

\subsection{Gaussian deformation}

For $\tau\geq0$, the univariate diagonal operator
\[
 T_\tau\!\left(\sum_{j=0}^d b_jz^j\right)
       =\sum_{j=0}^d e^{-\tau j^2}b_jz^j
\]
preserves real-rootedness. This is a classical consequence of
P\'olya--Schur theory \cite{PS14}: for $0<\rho<1$ the deformed
exponential
\[
 E_\rho(z)=\sum_{j=0}^{\infty}
          \frac{\rho^{j(j-1)/2}}{j!}z^j
\]
is a Laguerre--P\'olya function of type~I, and
$e^{-\tau j^2}=e^{-\tau j}(e^{-2\tau})^{j(j-1)/2}$; see
\cite[Introduction]{WangZhang18} for the deformed exponential and
its history. We also need preservation of simple real roots. On
polynomials of degree at most $d$, the operator $T_\tau$ is an
invertible real linear map. It therefore sends the open set of
full-degree polynomials with simple real roots into the interior of
the real-rooted locus. In particular, simple real roots remain
simple.

The argument below applies to a positive-semidefinite quadratic
form on the exponent lattice. The rank-one case $\mathcal Q(a,b)=b^2$ is the
one used to isolate a coefficient row.

\Needspace{9\baselineskip}
\begin{theorem}[Gaussian preservation]
\label{thm:gaussian-harnack}
Let $F=\sum_{m\in\mathbb Z^2}a_m x^{m_1}y^{m_2}$ be a real
Harnack polynomial with a two-dimensional Newton polygon, and let
$\mathcal Q$ be a positive-semidefinite real quadratic form on $\mathbb R^2$.
Then
\[
 F_t(x,y)=\sum_m e^{-t\mathcal Q(m)}a_m x^{m_1}y^{m_2},
 \qquad t\geq0,
\]
is a Harnack polynomial with the same Newton polygon.
If the compactified curve of $F$ is smooth and transverse to the
toric boundary, the same holds for every $F_t$.
\end{theorem}

\begin{proof}
The case $\mathcal Q=0$ is immediate. Suppose first that the compactification
of $F=0$ is smooth and meets the toric boundary transversely.
None of the nonzero coefficients vanishes under the deformation, so
the Newton polygon is fixed and the compactified curves avoid the
zero-dimensional toric strata.

Consider an edge of the Newton polygon, written
$m_0+jv$, $0\leq j\leq d$, where $v$ is primitive. Let $B$ be the
symmetric bilinear form satisfying $B(u,u)=\mathcal Q(u)$ for
every $u\in\mathbb R^2$, and write the edge
polynomial, after removing its Laurent monomial, as $h(z)$.
Its deformation is
\[
 h_t(z)
   =e^{-t\mathcal Q(m_0)}
       (T_{t\mathcal Q(v)}h)\bigl(e^{-2tB(m_0,v)}z\bigr).
\]
The initial roots are real, nonzero and simple. Since $\mathcal Q(v)\geq0$,
the univariate multiplier property shows that these properties
persist. Thus no finite-time degeneration occurs on the toric
boundary.

Smoothness, transversality and the Harnack topological arrangement
described in Section~\ref{subsec:harnack-definition} are open among
real equations with this Newton polygon. Suppose that there is a
first finite time $T$ at which the curve ceases to be smooth,
transverse and Harnack. By the fixed-Newton closure property recalled in
Section~\ref{subsec:harnack-definition}, $F_T$ is Harnack. Since the boundary
is transverse, any singularity at time $T$ is an ordinary solitary
node $p=(x_0,y_0)\in(\mathbb R^*)^2$.

Write $\mathcal Q(m)=m^{\top}\mathsf Qm$, where $\mathsf Q$ is a nonzero symmetric
positive-semidefinite matrix. Set
$D_1=x\partial_x$ and $D_2=y\partial_y$. The evolution satisfies
\[
 \partial_tF_t=-\sum_{\alpha,\beta=1}^2
                    \mathsf Q_{\alpha\beta}D_\alpha D_\beta F_t .
\]
Choose $\sigma\in\{1,-1\}$ so that
$H=\sigma\operatorname{Hess}F_T(p)$ is positive definite.
The implicit function theorem gives a nearby real critical point
$p(t)$ of $F_t$, with $p(T)=p$. Define
$\mu(t)=\sigma F_t(p(t))$. As the first derivatives of $F_T$
vanish at $p$, we have
\begin{equation}
\label{eq:inward-node}
 \mu'(T)
   =-\operatorname{tr}(S H)<0,\qquad
 S=
 \begin{pmatrix}x_0&0\\0&y_0\end{pmatrix}
 \mathsf Q
 \begin{pmatrix}x_0&0\\0&y_0\end{pmatrix}.
\end{equation}
Here $S$ is nonzero and positive semidefinite, so the strict
inequality follows from positive definiteness of $H$.

The real Morse lemma with parameters gives local coordinates
$\xi,\eta$ in which the equation is
\[
 \xi^2+\eta^2+\mu(t)=0.
\]
Since $\mu(T)=0$, inequality \eqref{eq:inward-node} implies
$\mu(t)>0$ for $t<T$ sufficiently close to $T$. Thus there are
no real points in a small neighbourhood of this node before time
$T$. This is incompatible with a nearby smooth Harnack curve:
each solitary node of $F_T$ must open into an oval. Indeed, if the limit has $r$ nodes and arithmetic genus $g$, its
compactified real locus outside disjoint small node neighbourhoods has
$g+1-r$ components. This topology is unchanged by a small
deformation. Each node neighbourhood contributes at most one oval,
and all $r$ ovals are needed to recover the $g+1$ components of a
smooth Harnack curve. This contradiction excludes a first
finite degeneration.

Finally, let $F$ be any Harnack polynomial. Approximate it, with
the same Newton polygon, by smooth Harnack polynomials transverse
to the boundary, using the density statement recalled above.
For each fixed $t$, their Gaussian deformations converge
coefficientwise to $F_t$ and retain the original Newton polygon.
The smooth case and the same fixed-Newton closure property imply
that $F_t$ is Harnack.
\end{proof}

For the rank-one form $\mathcal Q(a,b)=b^2$, the evolution equation is simply
\[
 \partial_tF_t=-(y\partial_y)^2F_t.
\]
At a solitary node the decisive inequality becomes
$\mu'(T)=-\sigma y_0^2(F_T)_{yy}(p)<0$.

\subsection{Extraction of a coefficient row}

\begin{theorem}[Real-rooted coefficient rows]
\label{thm:coefficient-rows}
Let
\[
 F(x,y)=\sum_k Q_k(x)y^k
\]
be a real Harnack polynomial with a two-dimensional Newton
polygon. Every nonzero $Q_k$ has only real zeros, counted with
multiplicity. In the polynomial case the number of these zeros is
$\deg Q_k$. For Laurent
polynomials, this statement is understood after removing a Laurent
monomial; equivalently, every zero in $\mathbb C^*$ is real.
\end{theorem}

The proof is based on Theorem~\ref{thm:gaussian-harnack}.
Gaussian damping and a positive rescaling of $y$ isolate any chosen
coefficient row through Harnack polynomials. A nonreal zero of that
row would force a nearby curve to have at least four points in one
logarithmic fibre. The argument below gives this contradiction
also for multiple zeros.

\begin{proof}
Fix $k$ with $Q_k\ne0$, and take the Gaussian deformation with
$\mathcal Q(a,b)=b^2$. Positive rescaling of a torus coordinate
preserves the Harnack property, so
\[
 G_t(x,y):=e^{-tk^2}F_t(x,e^{2kt}y)
       =\sum_j e^{-t(j-k)^2}Q_j(x)y^j
\]
is Harnack for each finite $t\geq0$. On compact subsets of
$(\mathbb C^*)^2$,
\[
 G_t(x,y)\longrightarrow y^kQ_k(x).
\]
The limiting Newton polygon has dimension at most one, so a
separate argument is needed at this last step.

Suppose that $Q_k$ has a nonreal zero $\alpha$, of any
multiplicity. Choose a small open disk $D$ about $\alpha$ whose
closure avoids $0$ and the real axis, with
$\overline D\cap\overline{D^*}=\varnothing$, where
$D^*=\{\overline z:z\in D\}$, and such that $Q_k$ has no zeros on
$\partial D$. On
$\partial D\times\{1/2\leq |y|\leq2\}$, the limiting function
$y^kQ_k(x)$ is bounded away from zero. Uniform convergence and
Rouch\'e's theorem imply that, for all sufficiently large $t$,
the function $G_t(\,\cdot\,,y)$ has a fixed positive number of
zeros in $D$, counted with multiplicity, for every
$1/2\leq |y|\leq2$.

Fix one such finite $t$. The projection of the irreducible curve
$G_t=0$ to the $y$-coordinate is nonconstant. There are only
finitely many critical values on its smooth locus and images of
singular points in $\mathbb C^*$. Choose
$r\in(1/2,2)$ such that the circle $|y|=r$ avoids all these
exceptional values. Then
\[
 \{(x,y)\in D\times\mathbb C^*:G_t(x,y)=0,\ |y|=r\}
\]
is a nonempty compact smooth one-dimensional manifold without
boundary. Compactness follows because $|y|=r$ is compact and
there are no zeros on $\partial D\times\{|y|=r\}$. In particular, it contains a circle $\Gamma$.
If $|x|$ is constant on $\Gamma$, the logarithmic map has an
infinite fibre. Otherwise, an intermediate value of $|x|$ is
attained at least twice on $\Gamma$, at distinct points $p_1,p_2$.
Complex conjugation gives two further distinct points
$\overline p_1,\overline p_2$ in the conjugate disk. All four
points have the same image under $\operatorname{Log}$.
Both alternatives contradict the bound \eqref{eq:harnack-fibres}
on logarithmic fibres. Thus no nonreal zero exists.
\end{proof}

\begin{corollary}[Lattice-line sections]
\label{cor:lattice-line-sections}
Let $F=\sum_m a_mx^{m_1}y^{m_2}$ be as in
Theorem~\ref{thm:coefficient-rows}. Let $m_0\in\mathbb Z^2$ and let
$v\in\mathbb Z^2$ be primitive. If $\ell=m_0+\mathbb Zv$ meets
$\supp F$, then the section
\[
 S_\ell(z)=\sum_{j:\,m_0+jv\in\operatorname{supp}F}
                       a_{m_0+jv}z^j
\]
has only real zeros in $\mathbb C^*$.
\end{corollary}

\begin{proof}
Complete $v$ to a basis of $\mathbb Z^2$ and perform the associated
monomial change of torus coordinates. On logarithmic coordinates
this is an invertible real linear change, so the Harnack property
is preserved. Up to a Laurent monomial, $S_\ell$ becomes a
coefficient row, and Theorem~\ref{thm:coefficient-rows} applies.
\end{proof}

\begin{remark}[Reduced equations and multiplicities]
\label{rem:reduced-equations}
The reducedness hypothesis in Definition~\ref{def:harnack} is
necessary. For example,
\[
 G(x,y)=x^2y+xy^2-4xy+x+y
\]
is a nodal Harnack polynomial: it is the four-punctured rational
Harnack curve with one contracted oval. This also follows from the
rational boundary criterion used below, with
$x=t(1-t)/(1+t)$ and $y=(t-1)/(t(1+t))$.
However, the coefficient of $y^2$ in $G^2$ is
\[
 (x^2-4x+1)^2+2x^2,
\]
which is strictly positive on $\mathbb R$ and has degree four.
Although $G$ and $G^2$ have the same underlying zero set, the second
equation is not a Harnack defining polynomial with its own Newton
polygon. On the other hand, repeated real zeros of a coefficient row
are allowed in Theorem~\ref{thm:coefficient-rows}.
\end{remark}
\subsection{Total nonnegativity and fixed-flux distributions}
\label{subsec:pf-rows}

Let $\ell$ be an affine lattice line of primitive direction $v$,
meaning that the two integer coordinates of $v$ are coprime.
Suppose its intersection with the Newton polygon of a real Harnack
polynomial contains precisely the lattice points
$m_0,m_0+v,\ldots,m_0+Dv$. Set
\[
 b_j=|a_{m_0+jv}|,\qquad
 \mathcal P_\ell(s)=\sum_{j=0}^D b_js^j.
\]
Here all $b_j$ are positive by \eqref{eq:harnack-support-sign}.

\begin{corollary}\label{cor:lattice-pf}
The polynomial $\mathcal P_\ell$ has only negative real roots. The sequence
$(b_0,\ldots,b_D)$ is a finite P\'olya-frequency sequence: with
$b_j=0$ outside $0\le j\le D$, the Toeplitz matrix
$(b_{j-i})_{i,j\ge0}$ is totally nonnegative: every finite minor is nonnegative.
Moreover,
\begin{equation}\label{eq:newton-row-inequalities}
 \left(\frac{b_j}{\binom Dj}\right)^2
 \ge
 \frac{b_{j-1}}{\binom D{j-1}}
 \frac{b_{j+1}}{\binom D{j+1}},
 \qquad 1\le j<D,
\end{equation}
or, equivalently,
\begin{equation}\label{eq:newton-explicit-factor}
 b_j^2\ge
 \frac{(j+1)(D-j+1)}{j(D-j)}b_{j-1}b_{j+1}.
\end{equation}
Thus the absolute coefficients are unimodal, strictly log-concave
when $D\ge2$, and have at most two adjacent maxima.
\end{corollary}

\begin{proof}
The quadratic sign law restricts to an affine sign law on a lattice
line, since $q(jv)=j q(v)$ modulo $2$. Hence an overall sign and
$s\mapsto\pm s$ turn its section polynomial into $\mathcal P_\ell$.
Corollary~\ref{cor:lattice-line-sections} makes the roots real,
and positive coefficients make them negative.
The finite P\'olya-frequency criterion
\cite[Theorem~6]{AESW1951} gives total nonnegativity; Newton's
inequalities give \eqref{eq:newton-row-inequalities}.
The factor in \eqref{eq:newton-explicit-factor} is greater than $1$,
which gives the remaining assertions.
\end{proof}

There is a probabilistic form of the same conclusion. In a positive
toroidal dimer model with a two-dimensional matching polygon,
sample matchings with probabilities proportional to
$\operatorname{wt}(D)$. Fix an attainable value of one coordinate of the integral flux
and let the other coordinate vary. After subtracting its
smallest attainable value, its conditional probability generating
function is
\[
 \frac{\mathcal P_\ell(s)}{\mathcal P_\ell(1)}
 =\prod_{j=1}^D\bigl((1-p_j)+p_js\bigr),
 \qquad 0<p_j<1.
\]
Here $p_j=(1+\lambda_j)^{-1}$, where $-\lambda_j<0$ are the roots
of $\mathcal P_\ell$, counted with multiplicity.
Thus, conditional on the fixed coordinate, the other flux coordinate
has the distribution of a constant plus a sum of independent Bernoulli
random variables. The representation concerns
the one-dimensional distribution; matching edges retain their dimer
correlations. It applies to uniform honeycomb matchings through
\eqref{eq:group-honeycomb}, and to the symmetric presentation
through its positive dimer realization.
The Toeplitz minors above are numerical. Coefficientwise total
positivity for cylindrical models is proved in
\cite[Theorem~1.1]{Pylyavskyy2026}.

\subsection{Resultants with separated real roots}
\label{subsec:separated-resultants}

The honeycomb construction also applies to sums of branches of
polynomial inverses.

\begin{theorem}[Separated-root resultants]
\label{thm:separated-resultant-rows}
Let $x,y$ be algebraically independent over $\mathbb R$, and let
\[
 a(t)=\prod_{i=1}^m(t-\alpha_i),\qquad
 b(t)=\prod_{j=1}^n(t-\beta_j),\qquad m,n\ge1,
\]
where all $\alpha_i,\beta_j$ are real; repeated roots are allowed.
Choose $\xi,\eta$ in an algebraic closure of $\mathbb R(x,y)$ satisfying
\[
 a(\xi)=x,\qquad b(\eta)=y,
\]
and put $\theta=\xi+\eta$. Then the polynomial in the indeterminate $z$
\[
 \mathcal R(x,y,z)=\operatorname{Res}_t\bigl(a(t)-x,b(z-t)-y\bigr)
\]
is the monic minimal polynomial of $\theta$ over $\mathbb R(x,y)$,
of degree $mn$ in $z$. If $a,b\in\mathbb Q[t]$, it is also minimal
over $\mathbb Q(x,y)$.

For every fixed real parameter $s$ satisfying
\[
 s>\max_i\alpha_i+\max_j\beta_j,
\]
the slice $R_s(x,y)=\mathcal R(x,y,s)$ is a real Harnack polynomial
with Newton polygon
\[
 \Delta(R_s)=\conv\{(0,0),(n,0),(0,m)\}.
\]
In particular, every nonzero coefficient row of $R_s$ in $x$ or $y$ is real-rooted,
with roots counted with multiplicity. The absolute coefficient rows
are finite P\'olya-frequency sequences and satisfy the Newton
inequalities of Corollary~\ref{cor:lattice-pf}.
\end{theorem}

\begin{proof}
Fix such an $s$. Use the cyclic matrices $C_d$ of
Section~\ref{subsec:uniform-honeycomb}, and put
\[
 A(x)=\operatorname{diag}(\alpha_1,\ldots,\alpha_m)+C_m(x),
 \qquad
 B(y)=\operatorname{diag}(\beta_1,\ldots,\beta_n)+C_n(y).
\]
Their characteristic polynomials are $a(t)-x$ and $b(t)-y$.
The resultant product formula therefore gives
\begin{align*}
 R_s(x,y)
 &=\det\bigl(sI_{mn}-A(x)\otimes I_n-I_m\otimes B(y)\bigr)\\
 &=\det\bigl(\operatorname{diag}_{i,j}(s-\alpha_i-\beta_j)
          -C_m(x)\otimes I_n-I_m\otimes C_n(y)\bigr).
\end{align*}
The matrix in the last determinant is the Kasteleyn matrix of the rectangular $m\times n$
honeycomb graph, with the same three edge types as in
Section~\ref{subsec:uniform-honeycomb}. Their underlying weights are
$s-\alpha_i-\beta_j$, $1$, and $1$, all positive, and their signs
are $+,-,-$. Each hexagonal face has sign product $+1$.
Parallel edges are retained when $m=1$ or $n=1$.

For a matching contributing $x^iy^j$, the numbers of edges of the
two step types are $mi$ and $nj$, respectively. Hence
$mi+nj\le mn$. The matchings using only one of the three edge types
give the vertices $(0,0),(n,0),(0,m)$, so the Newton polygon is
the stated triangle.

We first verify that $R_s$ is reduced. Choose
$\tau\in(\max_i\alpha_i,s-\max_j\beta_j)$ and set
$x_0=a(\tau)>0$, $y_0=b(s-\tau)>0$.
For $u\ne\tau$, comparison of the factors in $a$ and $b$ gives
\[
 \Re u\ge\tau\ \Longrightarrow\ |a(u)|>x_0,
 \qquad
 \Re u\le\tau\ \Longrightarrow\ |b(s-u)|>y_0.
\]
Thus $\tau$ is the unique common root of $a(t)-x_0$ and
$b(s-t)-y_0$. Since $a'(\tau)>0$, the product formula shows that
$R_s(x_0,y)$ has a simple zero at $y_0$.
The zero set of $R_s$ is the irreducible parametrized image
$t\mapsto(a(t),b(s-t))$, so $R_s$ is a scalar times a power of its
irreducible defining polynomial. The simple zero forces that power
to be one.

The product formula makes $\mathcal R$ monic of degree $mn$ in $z$,
and the common root $t=\xi$ shows that $\mathcal R(x,y,\theta)=0$.
The zero set of $\mathcal R$ is the irreducible image of
$\mathbb C^2$ under $(u,v)\mapsto(a(u),b(v),u+v)$.
The reduced slice $R_s$ excludes a proper power, so $\mathcal R$
is irreducible and is the asserted minimal polynomial.

The positive dimer spectral-curve theorem
\cite[Theorem~5.1]{KOS2006} now makes $R_s$ Harnack.
Theorem~\ref{thm:coefficient-rows} and
Corollary~\ref{cor:lattice-pf} give the row assertions.
\end{proof}

The following examples are over $\mathbb Q(x,y)$.

\begin{example}[Two square roots]
\label{ex:resultant-two-square-roots}
Take $a(t)=b(t)=t^2$. The element $\sqrt{x}+\sqrt{y}$ has minimal
polynomial
\[
 \mathcal R(x,y,z)=z^4-2(x+y)z^2+(x-y)^2.
\]
For $z=s>0$, the coefficients of $y^0$ and $y^1$, as polynomials
in $x$, have roots $s^2$, with
multiplicity two, and $-s^2$, respectively.
\end{example}

\begin{example}[A square root and a cube root]
\label{ex:resultant-square-cube-roots}
Take $a(t)=t^2$, $b(t)=t^3$. The element
$\sqrt{x}+\sqrt[3]{y}$ has minimal polynomial
\[
 \mathcal R(x,y,z)=(z^2-x)^3-2z(z^2+3x)y+y^2.
\]
For $z=s>0$, the coefficients of $y^0$ and $y^1$, as polynomials
in $x$, have roots $s^2$, with multiplicity three, and $-s^2/3$,
respectively.
\end{example}

\begin{example}[Input polynomials with nonzero roots]
\label{ex:resultant-shifted-quadratics}
Take $a(t)=t^2-1$, $b(t)=t^2-4$, whose roots are $\pm1$ and
$\pm2$. The element $\sqrt{x+1}+\sqrt{y+4}$ has minimal polynomial
\[
 \mathcal R(x,y,z)=z^4-2(x+y+5)z^2+(x-y-3)^2.
\]
The separation condition is $s>3$. For $z=s$, the coefficient of
$y^0$ has roots
\[
 (s-2)^2-1,\qquad (s+2)^2-1,
\]
and the coefficient of $y^1$ has root $3-s^2$.
\end{example}

For the elementary $n$-valued law, take $a(t)=b(t)=t^n$.
The product formulas give
\[
 \mathcal R(x,y,z)=\widetilde p_n(z^n;x,y)
                  =p_n((-1)^nx,(-1)^ny,z^n).
\]
Thus the formal sum $x^{1/n}+y^{1/n}$ has minimal degree $n^2$
over $\mathbb Q(x,y)$, whereas $\widetilde p_n(w;x,y)$, in a new
indeterminate $w$, is the degree-$n$ minimal polynomial of
$(x^{1/n}+y^{1/n})^n$.
In particular, $R_1(x,y)=p_n((-1)^nx,(-1)^ny,1)$.

The separation hypothesis cannot simply be omitted. For
\[
 a(t)=t(t^2-1),\qquad b(t)=(t^2-4)(t^2-9),\qquad s=0,
\]
both input polynomials have simple real roots, but direct elimination
gives $[y]R_0(x,y)=-35x^2-2304$, which has no real zeros.

\section{\texorpdfstring{The curve $\boldsymbol{F_n=0}$ is Harnack}{The curve Fn = 0 is Harnack}}
\label{sec:group-harnack}

Write
\[
 p_n(x,y,z)=P_n(e_1,e_2,e_3),\qquad
 e_1=x+y+z,\quad e_2=xy+yz+zx,\quad e_3=xyz,
\]
and put
\begin{equation}\label{eq:affine-symmetric-curve}
 F_n(u,v)=P_n(1,u,v).
\end{equation}
The weighted degrees of $e_1,e_2,e_3$ are $1,2,3$, respectively, so that
\[
 P_n(e_1,e_2,e_3)
 =e_1^nF_n\left(\frac{e_2}{e_1^2},\frac{e_3}{e_1^3}\right).
\]
Since $p_n(x,0,0)=x^n$, we have $F_n(0,0)=1$.
For $n\geq2$, irreducibility of $p_n$ implies irreducibility of $P_n$,
and localizing at $e_1$ then implies irreducibility of $F_n$.
The first three polynomials are
\[
 F_1=1,\qquad F_2=1-4u,\qquad F_3=1-27v.
\]
Their Newton polygons have dimension less than two. Throughout the
remainder of this section we assume $n\geq4$.

\begin{theorem}\label{thm:symmetric-harnack}
For every $n\geq4$, the curve $F_n(u,v)=0$ is a rational simple Harnack
curve in the sense of Definition~\ref{def:harnack}.
Its Newton polygon is
\begin{equation}\label{eq:symmetric-newton}
\Delta_n=
\begin{cases}
 \operatorname{conv}\{(j,k)\in\mathbb{Z}_{\geq0}^2:2j+3k\leq n\},
       & n\ \text{even},\\[2mm]
 \operatorname{conv}\bigl(\{(0,0)\}\cup
 \{(j,k)\in\mathbb{Z}_{\geq0}^2:k\geq1,\ 2j+3k\leq n\}\bigr),
       & n\ \text{odd}.
\end{cases}
\end{equation}
\end{theorem}

Here rational means that the normalization of the toric
compactification is $\mathbb P^1$.
Theorem~\ref{thm:separated-resultant-rows} gives the Harnack property
of $p_n(x,y,1)=0$, whereas the passage to $F_n$ is the symmetric quotient
\[
 (x:y:z)\longmapsto
 \left(\frac{xy+yz+zx}{(x+y+z)^2},
       \frac{xyz}{(x+y+z)^3}\right),\qquad x+y+z\ne0.
\]
This is not an invertible monomial change of torus coordinates, so
the resultant theorem supplies no preservation statement for this map.
For example, \eqref{eq:symmetric-newton} gives the quadrilateral
\[
 \Delta_8=\conv\{(0,0),(4,0),(1,2),(0,2)\},
\]
whereas every slice $R_s$ in Theorem~\ref{thm:separated-resultant-rows}
has a triangular Newton polygon. An invertible monomial change
preserves the number of vertices. Thus $F_n$ cannot in general be
obtained from one of these slices by such a change.
To prove Theorem~\ref{thm:symmetric-harnack}, we describe the
normalization and the cyclic order of its boundary parameters.

\subsection{A rational parametrization and its boundary parameters}

Let $r_1,r_2,r_3$ be auxiliary coordinates with $r_1+r_2+r_3=0$, and set
\[
 \begin{gathered}
 s_2=-(r_1r_2+r_2r_3+r_3r_1),\qquad s_3=r_1r_2r_3,
 \\
 S_n(s_2,s_3)=r_1^n+r_2^n+r_3^n.
 \end{gathered}
\]
The Newton identities give
\begin{equation}\label{eq:power-sum-expansion}
 S_n(s_2,s_3)=
 \sum_{\substack{i,j\geq0\\2i+3j=n}}
 \frac{n}{i+j}\binom{i+j}{j}s_2^is_3^j,
 \qquad n\geq1.
\end{equation}
For example, this follows by taking coefficients in the formal variable $w$ in
$-\log(1-s_2w^2-s_3w^3)=\sum_{n\geq1}S_n(s_2,s_3)w^n/n$.
Set
\[
 \eta_n=n\bmod2\in\{0,1\},\qquad
 h_n=\frac{n-3\eta_n}{2},\qquad
 t=\frac{s_3^2}{s_2^3}.
\]
The ratio $t$ is unchanged by common rescaling of the source coordinates.
We initially compute where $s_2\ne0$; the resulting rational functions
extend to the projective parameter line, with $t=\infty$ when $s_2=0$.
Define the polynomial $H_n$ by
\begin{equation}\label{eq:H-definition}
 S_n(s_2,s_3)=s_2^{h_n}s_3^{\eta_n}H_n(t).
\end{equation}
In particular,
\begin{equation}\label{eq:H-coefficients}
 H_n(t)=\sum_{r=0}^{\lfloor h_n/3\rfloor}
 \frac{n}{h_n+\eta_n-r}
 \binom{h_n+\eta_n-r}{2r+\eta_n}t^r.
\end{equation}
The three pair products $r_1r_2,r_2r_3,r_3r_1$ have elementary symmetric
functions $-s_2,0,s_3^2$. Hence
\begin{equation}\label{eq:B-definition}
 (r_1r_2)^n+(r_2r_3)^n+(r_3r_1)^n=s_2^nB_n(t),
\end{equation}
where
\begin{equation}\label{eq:B-coefficients}
 B_n(t)=\sum_{r=0}^{\lfloor n/3\rfloor}
 (-1)^{n-r}\frac{n}{n-2r}\binom{n-2r}{r}t^r.
\end{equation}
Equivalently, $B_n(t)$ is the sum of the $n$th powers of the roots of
$\lambda^3+\lambda^2-t$.
We shall use the degrees
\begin{equation}\label{eq:HB-degrees}
 d_H:=\deg H_n=\left\lfloor\frac{n-3\eta_n}{6}\right\rfloor,
 \qquad
 d_B:=\deg B_n=\left\lfloor\frac n3\right\rfloor,
\end{equation}
and
\[
 H_n(0)=\begin{cases}2,&n\text{ even},\\n,&n\text{ odd},\end{cases}
 \qquad B_n(0)=(-1)^n.
\]

\begin{proposition}\label{prop:group-parametrization}
The normalization of the toric compactification of $F_n(u,v)=0$
is the projective line $\mathbb P^1_t$, with coordinate functions
\begin{equation}\label{eq:group-parametrization}
 u(t)=\frac{B_n(t)}{t^{\eta_n}H_n(t)^2},\qquad
 v(t)=\frac{t^{h_n}}{H_n(t)^3}.
\end{equation}
\end{proposition}

\begin{proof}
Under \eqref{eq:power-triangle},
\[
 e_1=S_n(s_2,s_3),\qquad e_2=s_2^nB_n(t),\qquad e_3=s_3^n.
\]
Substitution into $u=e_2/e_1^2$ and $v=e_3/e_1^3$ gives
\eqref{eq:group-parametrization}.

We also verify that $t$ is a normalization parameter, rather than a
multiple-cover parameter. The morphism
\[
 \begin{gathered}
 \{[r_1:r_2:r_3]\in\mathbb{P}^2:r_1+r_2+r_3=0\}
 \longrightarrow\mathbb{P}^2,\\
 [r_1:r_2:r_3]\longmapsto[r_1^n:r_2^n:r_3^n],
 \end{gathered}
\]
is generically injective. Indeed, two preimages differ, after a common
rescaling, by $n$th roots of unity $\xi_1,\xi_2,\xi_3$; if these are not
all equal, the additional equation
$\xi_1r_1+\xi_2r_2+\xi_3r_3=0$ cuts the source line in at most one point.
There are only finitely many such triples.
This birational map is $S_3$-equivariant. The invariant rational function
field of the source line is
$\mathbb{C}(s_3^2/s_2^3)=\mathbb{C}(t)$: symmetric homogeneous invariants on
$r_1+r_2+r_3=0$ are generated by $s_2$ and $s_3$ of degrees $2$ and $3$.
On the target, $u,v$ determine the unordered projective triple
$[x:y:z]$ whenever $e_1\ne0$: after rescaling to $e_1=1$, the
coordinates are the roots of $\lambda^3-\lambda^2+u\lambda-v$.
Thus the induced map on the quotients is birational, as asserted.
\end{proof}

We next locate the zeros of $H_n$ and $B_n$.

\begin{lemma}\label{lem:HB-roots}
Every zero of $H_n$ is simple and negative. Every zero of $B_n$ is
simple and belongs to $(4/27,\infty)$.
\end{lemma}

\begin{proof}
Take
\[
 r_1=e^{i\theta},\qquad r_2=e^{-i\theta},\qquad r_3=-2\cos\theta.
\]
Then
\begin{equation}\label{eq:theta-parameter}
 s_2=4\cos^2\theta-1,\qquad s_3=-2\cos\theta,
 \qquad
 t(\theta)=\frac{4\cos^2\theta}{(4\cos^2\theta-1)^3}.
\end{equation}
The function $t(\theta)$ increases strictly from $4/27$ to $+\infty$
on $(0,\pi/3)$ and from $-\infty$ to $0$ on $(\pi/3,\pi/2)$.

First let $\pi/3<\theta<\pi/2$. We have
\[
 S_n(s_2,s_3)=2\cos(n\theta)+(-2\cos\theta)^n.
\]
At the consecutive sample angles
\[
 \theta_j=\frac{j\pi}{n},\qquad
 \left\lceil\frac n3\right\rceil\leq j\leq
 \left\lfloor\frac n2\right\rfloor,
\]
this expression has sign $(-1)^j$, since
$|(-2\cos\theta_j)^n|\leq1$.
The endpoint $\theta=\pi/3$, when present, is harmless; and
$\theta=\pi/2$ is present only for even $n$, when the expression is
nonzero. The intermediate value theorem gives a zero in every interval
between consecutive sample angles. The number of intervals is
\[
 \left\lfloor\frac n2\right\rfloor-
 \left\lceil\frac n3\right\rceil
 =\left\lfloor\frac{n-3\eta_n}{6}\right\rfloor=d_H.
\]
On the open interval, the factor $s_2^{h_n}s_3^{\eta_n}$ in
\eqref{eq:H-definition} never vanishes. The strictly increasing map
\eqref{eq:theta-parameter} therefore gives $d_H$ distinct negative zeros
of the degree-$d_H$ polynomial $H_n$. They exhaust its zeros and are
simple.

For $0<\theta<\pi/3$, the pair products give
\[
 (r_1r_2)^n+(r_2r_3)^n+(r_3r_1)^n
 =1+2(-2\cos\theta)^n\cos(n\theta).
\]
At $\theta_j=j\pi/n$, with $0\leq j\leq\lfloor n/3\rfloor$,
this has sign $(-1)^{n+j}$, since $2\cos\theta_j\geq1$.
There are $\lfloor n/3\rfloor$ intervening intervals. Using
\eqref{eq:B-definition} and \eqref{eq:theta-parameter}, we obtain that
many distinct zeros of $B_n$ in $(4/27,\infty)$.
Again the degree count gives all zeros and their simplicity.
\end{proof}

\subsection{\emph{Proof of Theorem~\ref{thm:symmetric-harnack}}}

We use the following criterion for rational simple Harnack curves
\cite[\S~3.1, equations~(4)--(5)]{Olarte21}.
Let $\nu:\mathbb P^1\to C\subset X_\Delta$ be a real birational
parametrization of a curve with Newton polygon $\Delta$.
The \emph{boundary parameters} are the points of
$\mathbb P^1$ mapped to the toric boundary. Then $C$ is Harnack
precisely when all boundary parameters are real and those belonging
to successive boundary divisors lie in pairwise disjoint arcs of
$\mathbb R\mathbb P^1$, in the cyclic order of the polygon's edges
after a choice of orientation. Each parameter is recorded with its
intersection multiplicity. Repetitions are permitted within one
edge group; parameters belonging to different groups are distinct.
The relation between parameter valuations and Newton edge lengths
is recalled in the same reference.

By Lemma~\ref{lem:HB-roots}, the zeros of $H_n$, the zeros of
$B_n$, and $0$ are pairwise disjoint. Together with infinity,
they contain all zeros and poles of the coordinate functions in
\eqref{eq:group-parametrization}.
For a rational function $f$, $\operatorname{ord}_{t_0}f$ is its
vanishing order at $t_0$, negative for a pole; at infinity we use
the local coordinate $1/t$. The valuation vectors are
\begin{center}
\begin{tabular}{ccc}\toprule
parameter $t_0$ & number of points & $(\operatorname{ord}_{t_0}u,\operatorname{ord}_{t_0}v)$\\
\midrule
zeros of $H_n$ & $d_H$ & $(-2,-3)$\\
$0$ & $1$ & $(-\eta_n,h_n)$\\
zeros of $B_n$ & $d_B$ & $(1,0)$\\
$\infty$ & $1$ & $(\eta_n+2d_H-d_B,3d_H-h_n)$\\
\bottomrule\end{tabular}
\end{center}
The vector at infinity is
\begin{equation}\label{eq:infinity-vector}
 \begin{cases}
 (0,0),& n\equiv0\pmod3,\\
 (-1,-2),& n\equiv1\pmod3,\\
 (0,-1),& n\equiv2\pmod3.
 \end{cases}
\end{equation}
A zero vector is omitted from the boundary data. All nonzero vectors
are primitive, except for $(0,h_n)$ when $n$ is even; this represents a
single boundary point of contact order $h_n=n/2$.

These vectors and multiplicities give the inward normals and lattice
lengths of the polygon \eqref{eq:symmetric-newton}, up to translation.
Both the actual polygon and the polygon in \eqref{eq:symmetric-newton}
have minimum coordinate values zero, so the translation is zero.
For the actual polygon this follows from $F_n(0,0)=1$ and the
nonnegativity of its exponents. For completeness, its vertices are
listed below, in boundary
order, with consecutive repetitions omitted:
\begin{center}
\begin{tabular}{cl}\toprule
$n$ & vertices of $\Delta_n$\\
\midrule
$6\ell$ & $(0,0),(3\ell,0),(0,2\ell)$\\
$6\ell+1$ & $(0,0),(3\ell-1,1),(2,2\ell-1),(0,2\ell)$\\
$6\ell+2$ & $(0,0),(3\ell+1,0),(1,2\ell),(0,2\ell)$\\
$6\ell+3$ & $(0,0),(3\ell,1),(0,2\ell+1)$\\
$6\ell+4$ & $(0,0),(3\ell+2,0),(2,2\ell),(0,2\ell+1)$\\
$6\ell+5$ & $(0,0),(3\ell+1,1),(1,2\ell+1),(0,2\ell+1)$\\
\bottomrule\end{tabular}
\end{center}
Only rows with $n\geq4$ are being used.

The boundary parameter groups occur in the order
\[
 \{H_n=0\}\subset(-\infty,0),\qquad
 0,\qquad
 \{B_n=0\}\subset(4/27,\infty),\qquad
 \infty.
\]
Their normal vectors occur in the same clockwise cyclic order. For
example,
\[
 \det\begin{pmatrix}-2&-\eta_n\\-3&h_n\end{pmatrix}=-n<0,
 \qquad
 \det\begin{pmatrix}-\eta_n&1\\h_n&0\end{pmatrix}=-h_n<0,
\]
and the remaining transitions follow immediately from
\eqref{eq:infinity-vector}; empty groups are omitted.
The rational Harnack criterion therefore applies. In the even case,
the contact order $h_n$ at $t=0$ is represented by repeating that
parameter $h_n$ times within its single edge group.\qed

\begin{remark}\label{rem:group-boundary-tangency}
For even $n=2m\geq4$, the sole nontransverse boundary intersection above lies
at $(u,v)=(1/4,0)$. Indeed, \eqref{eq:group-parametrization} gives
\[
 u(t)=\frac14-\frac{m^2}{4}t+O(t^2),\qquad
 v(t)=\frac18t^m+O(t^{m+1}).
\]
Thus the curve is smooth there, with contact order $m$ with $v=0$.
This agrees with the known identity
$F_{2m}(u,0)=(1-4u)^m$ from
\cite[Proposition~3.1]{BardakovKozlovskaya2023}.
\end{remark}

\section{Coefficient Laws in the Two Bases}
\label{sec:symmetric-coefficients}

We now apply the general results to the two toric presentations.
The uniform honeycomb model treats the original monomials directly;
Theorem~\ref{thm:symmetric-harnack} supplies the Harnack property
needed for the elementary symmetric expansion.

\subsection{The original monomial basis}
\label{subsec:original-coefficients}

Write
\begin{equation}\label{eq:original-expansion}
 p_n(x,y,z)=\sum_{i+j+k=n}a_{i,j,k}^{(n)}x^iy^jz^k,
\end{equation}
where all exponents are nonnegative, and put
\[
 \mathcal R_{n,k}(u)=[z^k]p_n(1,u,z)
 =\sum_{j=0}^{D}a_{D-j,j,k}^{(n)}u^j,
 \quad D=n-k,\quad 0\le k\le n.
\]

\begin{theorem}[Original monomial coefficients]
\label{thm:original-coefficients}
For every $n\ge1$ and every triple $i+j+k=n$,
\begin{equation}\label{eq:original-symmetric-sign}
 a_{i,j,k}^{(n)}\ne0,
 \qquad
 \sgn a_{i,j,k}^{(n)}=(-1)^{ij+ik+jk}.
\end{equation}
Its absolute value counts uniform honeycomb matchings of the
corresponding flux. Every row $\mathcal R_{n,k}$ has degree $D=n-k$,
is palindromic, and has exactly $D$ real nonzero roots, counted with
multiplicity. For $D>0$, their sign is $(-1)^D$; for $D=0$,
$\mathcal R_{n,n}=1$. Palindromicity means that
\begin{equation}\label{eq:original-palindromic-row}
 \mathcal R_{n,k}(u)=u^D\mathcal R_{n,k}(1/u).
\end{equation}
The absolute coefficient rows satisfy
Corollary~\ref{cor:lattice-pf}, with $D=n-k$.
\end{theorem}

\begin{proof}
The honeycomb identity \eqref{eq:group-honeycomb} and
\eqref{eq:harnack-support-sign} give full support in the degree-$n$
triangle. The constant coefficient of $p_n(x,y,1)$ is $1$, and the boundary identity
\[
 p_n(x,0,1)=(1-(-1)^nx)^n
\]
and symmetry in $x,y$ fix the affine part of the quadratic sign:
\begin{equation}\label{eq:original-coordinate-sign}
 \sgn[x^iy^j]p_n(x,y,1)
 =(-1)^{ij+(n+1)(i+j)}=(-1)^{ij+ik+jk},
 \qquad k=n-i-j.
\end{equation}
The counting interpretation is \eqref{eq:flux-partition-function}
with unit weights.

The honeycomb spectral curve is Harnack, so
Theorem~\ref{thm:coefficient-rows} applied to $p_n(1,u,v)$ makes
every $\mathcal R_{n,k}$ real-rooted. Full support gives its exact
degree and a nonzero constant term. For
\[
 \mathcal R_{n,k}^{\mathrm{abs}}(s)=\sum_{j=0}^D|a_{D-j,j,k}^{(n)}|s^j,
\]
the sign law gives
\begin{equation}\label{eq:original-row-sign-correction}
 \mathcal R_{n,k}(u)
 =(-1)^{kD}\mathcal R_{n,k}^{\mathrm{abs}}\bigl((-1)^{D+1}u\bigr).
\end{equation}
Corollary~\ref{cor:lattice-pf} gives negative roots for
$\mathcal R_{n,k}^{\mathrm{abs}}$ and all the coefficient inequalities.
Equation~\eqref{eq:original-row-sign-correction} gives the root signs,
and symmetry in $x,y$ gives \eqref{eq:original-palindromic-row}.
\end{proof}

The roots occur in reciprocal pairs; every odd-degree row has the
root $-1$. Repeated roots already occur on the boundary:
\[
 \mathcal R_{n,0}(u)=(1-(-1)^nu)^n.
\]
By symmetry, the same conclusions hold when expanding in powers
of $x$ or $y$ instead of $z$. Each absolute row increases strictly
toward its central term or central pair, then decreases strictly.

\begin{corollary}[Balanced maximum]
\label{cor:balanced-maximum}
For every $n\ge1$, the largest absolute monomial coefficients of
$p_n$ occur exactly at the balanced triples:
\begin{equation}\label{eq:balanced-maximum}
 |a_{i,j,k}^{(n)}|=\max_{\substack{r,s,t\ge0\\r+s+t=n}}|a_{r,s,t}^{(n)}|
 \quad\Longleftrightarrow\quad
 \max(i,j,k)-\min(i,j,k)\le1.
\end{equation}
There is one maximizing triple when $3\mid n$ and three otherwise.
\end{corollary}

\begin{proof}
If $i\ge j+2$, palindromicity and strict log-concavity of the row
with fixed $k$ give
\[
 |a_{i,j,k}^{(n)}|<|a_{i-1,j+1,k}^{(n)}|.
\]
Moving one unit from a largest exponent to a smallest one therefore
strictly increases the magnitude until the triple is balanced.
All balanced triples are permutations of one another, so symmetry
makes their magnitudes equal.
\end{proof}

For example,
\[
 p_3(1,u,z)=(1+u)^3+3(u^2-7u+1)z+3(1+u)z^2+z^3.
\]
The middle quadratic has the positive reciprocal roots
$(7\pm3\sqrt5)/2$; the other nonconstant rows have only the root
$-1$, of multiplicities three and one. The maximum magnitude is
$21$, attained only by $a_{1,1,1}^{(3)}=-21$.

\subsection{The affine quadratic sign on the root lattice}
\label{subsec:a2-signs}

For the original homogeneous expansion, the affine exponent lattice
and its difference lattice are
\[
 A_n=\{(i,j,k)\in\mathbb Z^3:i+j+k=n\},\qquad
 M=\{(r,s,t)\in\mathbb Z^3:r+s+t=0\}.
\]
Thus $M$ is the root lattice of type $A_2$, and the support is every
lattice point of the triangle $\Delta_n^{\mathrm{orig}}
=A_{n,\mathbb R}\cap\mathbb R_{\ge0}^3$.
The sign exponent
$s_n(i,j,k)=ij+ik+jk\pmod2$ is an $S_3$-invariant affine quadratic
function on $A_n/2M$. For $m\in A_n$ and $u,v\in M$, its polarization is
\[
 s_n(m+u+v)+s_n(m+u)+s_n(m+v)+s_n(m)
 =u_1v_1+u_2v_2+u_3v_3\pmod2.
\]
On $M/2M$ this dot pairing is alternating and nondegenerate:
the basis $(-1,1,0),(-1,0,1)$ has pairing $1$.
Choosing $(n,0,0)$ as origin gives
\[
 q_n(j,k)=jk+(n+1)(j+k)\pmod2.
\]
The symmetric expression $s_n$ therefore describes the same spin
sign pattern without distinguishing a coordinate.

For the multiplication convention \eqref{eq:multiplication-convention},
the corresponding sign is instead
\[
 \sgn[x^iy^jz^k]\widetilde p_n=(-1)^{ij+i+j}.
\]
The change multiplies the entire $z^k$-row by
$(-1)^{n(n-k)}$. Its roots, their multiplicities and signs, the
absolute coefficient inequalities, and the balanced maximum are
therefore unchanged.

\subsection{Support and signs in elementary symmetric functions}

Write
\begin{equation}\label{eq:coefficient-expansion}
 P_n(e_1,e_2,e_3)=
 \sum_{i+2j+3k=n}b_{i,j,k}^{(n)}e_1^ie_2^je_3^k.
\end{equation}
A triple $(i,j,k)$ is \emph{admissible} if it consists of nonnegative
integers and satisfies the displayed weighted-degree condition.
Admissibility is a condition on possible monomials; it does not
already assert that their coefficients are nonzero.

\begin{theorem}\label{thm:symmetric-sign-support}
For every $n\ge1$ and every admissible triple $(i,j,k)$,
\begin{equation}\label{eq:vanishing-law}
 b_{i,j,k}^{(n)}=0
 \quad\Longleftrightarrow\quad
 n\text{ is odd},\quad k=0,\quad j>0.
\end{equation}
Every remaining coefficient satisfies
\begin{equation}\label{eq:universal-sign-law}
 \operatorname{sgn}b_{i,j,k}^{(n)}
 =(-1)^{jk+(n+1)j+k}.
\end{equation}
\end{theorem}

For even $n$, formula~\eqref{eq:universal-sign-law} gives sign $(-1)^j$
when $k$ is even and sign $-1$ when $k$ is odd. For odd $n$, it gives
positive coefficients when $k$ is even and sign $(-1)^{j+1}$ when
$k$ is odd, apart from the zero coefficients specified by
\eqref{eq:vanishing-law}.
The even nonvanishing assertion is Conjecture~3.3(2) of
\cite{BardakovKozlovskaya2023}.
For even $n$, the sign and nonvanishing formulas are also stated in
\cite[Theorem~1.1]{Jadav2026}, together with simple real-rootedness for
$n\ge132$ and $2\le k\le\lfloor(n-3)/3\rfloor$.
The argument below derives the coefficient laws for all orders from
the Harnack structure.

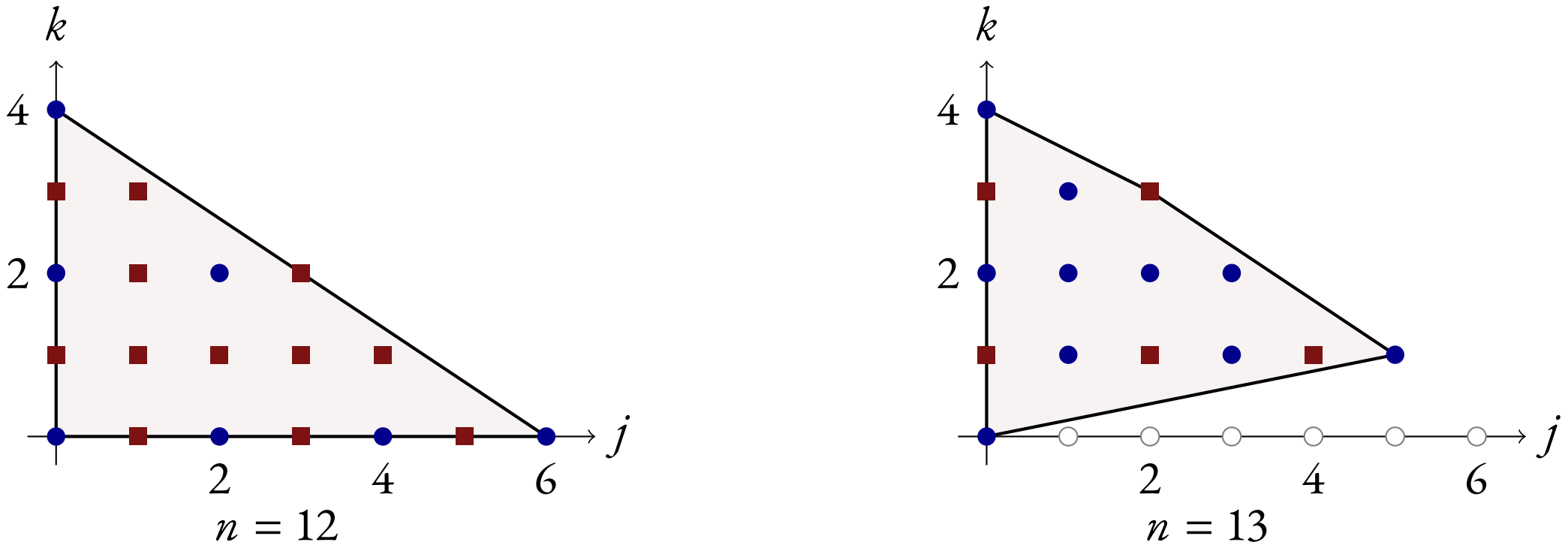
\begin{figure}[htbp]
\centering
\begin{tikzpicture}[x=0.72cm,y=0.72cm,font=\small]
  \begin{scope}
    \fill[paperred!5] (0,0)--(6,0)--(0,4)--cycle;
    \draw[thick] (0,0)--(6,0)--(0,4)--cycle;
    \draw[->] (-0.35,0)--(6.6,0) node[right]{$j$};
    \draw[->] (0,-0.35)--(0,4.6) node[above]{$k$};
    \foreach \b in {0,...,6}{\foreach \c in {0,...,4}{
      \pgfmathtruncatemacro{\ok}{2*\b+3*\c<=12}
      \ifnum\ok=1
        \pgfmathtruncatemacro{\parity}{mod(\b*\c+13*\b+\c,2)}
        \ifnum\parity=0 \fill[blue!55!black] (\b,\c) circle(2.3pt);
        \else \fill[paperred] (\b-0.11,\c-0.11) rectangle (\b+0.11,\c+0.11);\fi
      \fi
    }}
    \foreach \b in {2,4,6}{\node[below] at(\b,-0.08){$\b$};}
    \foreach \c in {2,4}{\node[left] at(-0.08,\c){$\c$};}
    \node[below] at(2.7,-0.65){$n=12$};
  \end{scope}
  \begin{scope}[xshift=8.2cm]
    \fill[paperred!5] (0,0)--(5,1)--(2,3)--(0,4)--cycle;
    \draw[thick] (0,0)--(5,1)--(2,3)--(0,4)--cycle;
    \draw[->] (-0.35,0)--(6.6,0) node[right]{$j$};
    \draw[->] (0,-0.35)--(0,4.6) node[above]{$k$};
    \foreach \b in {0,...,6}{\foreach \c in {0,...,4}{
      \pgfmathtruncatemacro{\ok}{2*\b+3*\c<=13}
      \ifnum\ok=1
        \ifnum\c=0
          \ifnum\b=0 \fill[blue!55!black] (\b,\c) circle(2.3pt);
          \else \draw[draw=gray,fill=white,fill opacity=1] (\b,\c) circle(2.3pt);\fi
        \else
          \pgfmathtruncatemacro{\parity}{mod(\b*\c+14*\b+\c,2)}
          \ifnum\parity=0 \fill[blue!55!black] (\b,\c) circle(2.3pt);
          \else \fill[paperred] (\b-0.11,\c-0.11) rectangle (\b+0.11,\c+0.11);\fi
        \fi
      \fi
    }}
    \foreach \b in {2,4,6}{\node[below] at(\b,-0.08){$\b$};}
    \foreach \c in {2,4}{\node[left] at(-0.08,\c){$\c$};}
    \node[below] at(2.7,-0.65){$n=13$};
  \end{scope}
\end{tikzpicture}
\caption{The symmetric Newton polygons for orders $12$ and $13$.
Blue circles and red squares denote positive and negative coefficients.
White circles with gray outlines denote admissible monomials with zero coefficient.
The coordinates are the exponents of $e_2$ and $e_3$; the
$e_1$-exponent is $n-2j-3k$.}
\label{fig:newton-support}
\end{figure}

The following two coefficients fix the affine ambiguity in the
Kasteleyn sign. Set
\[
 \mathcal B_n=\binom{2n-1}{n-1},\qquad
 \mathcal C_n=\binom{3n-1}{n-1}.
\]

\begin{lemma}\label{lem:sign-normalization-coefficients}
For $n\ge3$,
\begin{equation}\label{eq:first-normalizing-coefficient}
 b_{n-3,0,1}^{(n)}=n\bigl(2+(-1)^n-\mathcal B_n\bigr)<0.
\end{equation}
For odd $n\ge5$,
\begin{equation}\label{eq:second-normalizing-coefficient}
 b_{n-5,1,1}^{(n)}
     =n\bigl(2-3\mathcal B_n+\mathcal C_n\bigr)>0.
\end{equation}
\end{lemma}

\begin{proof}
Put $J_n(z)=\partial_xp_n(0,1,z)$ and $\gamma^n=z$.
The product formula for $p_n$ gives
\[
 p_n(x,1,z)=\prod_{s=0}^{n-1}
       \bigl((\gamma+\zeta^s)^n-(-1)^nx\bigr).
\]
The root-of-unity filter yields the formal power series
\[
 \sum_{s=0}^{n-1}(\gamma+\zeta^s)^{-n}
 =n\sum_{r\ge0}(-1)^{nr}
       \binom{(r+1)n-1}{n-1}z^r.
\]
Consequently
\begin{equation}\label{eq:derivative-normalization}
 J_n(z)=-(-1)^n n(z-(-1)^n)^n
       \bigl(1+(-1)^n\mathcal B_nz+\mathcal C_nz^2+O(z^3)\bigr).
\end{equation}
The known boundary identities
\cite[Proposition~3.1]{BardakovKozlovskaya2023} are
\begin{equation}\label{eq:zero-third-boundary}
 P_{2m}(e_1,e_2,0)=(e_1^2-4e_2)^m,
 \qquad
 P_{2m+1}(e_1,e_2,0)=e_1^{2m+1}.
\end{equation}
At $(x,y,z)=(0,1,z)$ we have
$(e_1,e_2,e_3)=(1+z,z,0)$ and
$\partial_x(e_1,e_2,e_3)=(1,1+z,z)$.
For odd $n$, differentiation of \eqref{eq:coefficient-expansion} gives
\[
 J_n(z)=n(1+z)^{n-1}
       +z\sum_j b_{n-3-2j,j,1}^{(n)}(1+z)^{n-3-2j}z^j.
\]
Comparing the coefficients of $z$ and $z^2$ with
\eqref{eq:derivative-normalization} proves both formulas in the odd
case. For even $n$, the derivative of the $k=0$ part is
$-n(1+z)(1-z)^{n-2}$; comparison of the coefficient of $z$ gives
$b_{n-3,0,1}^{(n)}=n(3-\mathcal B_n)$.
The first sign is immediate. For the second, note that
\[
 \frac{\mathcal C_n}{\mathcal B_n}
   =\prod_{i=1}^{n-1}\frac{2n+i}{n+i}
   >\left(\frac32\right)^{n-1}>3
 \qquad(n\ge5).\qedhere
\]
\end{proof}

\begin{proof}[Proof of Theorem~\ref{thm:symmetric-sign-support}]
The polynomials for $n=1,2,3$ are
$P_1=e_1$, $P_2=e_1^2-4e_2$, and $P_3=e_1^3-27e_3$, so these cases
are immediate. Assume $n\ge4$.
Theorem~\ref{thm:symmetric-harnack} and
\eqref{eq:harnack-support-sign} show that the support of $F_n$
is exactly $\Delta_n\cap\mathbb Z^2$. By the formula for $\Delta_n$
in that theorem, these lattice points are precisely
\[
 \{(j,k)\in\mathbb Z_{\ge0}^2:2j+3k\le n\}
\]
for even $n$, and
\[
 \{(0,0)\}\ \cup\
 \{(j,k)\in\mathbb Z_{\ge0}^2:k\ge1,\ 2j+3k\le n\}
\]
for odd $n$. This proves \eqref{eq:vanishing-law}.
The Kasteleyn sign formula, including the possible real coordinate
rescalings of the inverse theorem, gives
\[
 \operatorname{sgn}[u^jv^k]F_n
       =(-1)^{jk+\alpha j+\beta k+\nu}.
\]
The constant coefficient is $1$, hence $\nu=0$.
The first formula in Lemma~\ref{lem:sign-normalization-coefficients}
gives $\beta=1$.
For even $n$, \eqref{eq:zero-third-boundary} gives $\alpha=1$.
For odd $n$, the positive coefficient at $(j,k)=(1,1)$ in the second
formula of the lemma gives $\alpha=0$.
Thus $\alpha\equiv n+1\pmod2$, proving
\eqref{eq:universal-sign-law}.
\end{proof}

\subsection{The two sign laws under partition indexing}
\label{subsec:partition-signs}

The symmetric exponent lattice is
\[
 A_n^{\mathrm{sym}}
 =\{(i,j,k)\in\mathbb Z^3:i+2j+3k=n\}.
\]
Write $\Delta_n^{\mathrm{sym}}=\conv(\supp P_n)
\subset A_{n,\mathbb R}^{\mathrm{sym}}$. Projection to $(j,k)$
identifies this with the polygon $\Delta_n$ of
Theorem~\ref{thm:symmetric-harnack} when $n\ge4$; for $n\le3$
it is a point or a segment.
The difference lattice of $A_n^{\mathrm{sym}}$ has basis
$(-2,1,0),(-3,0,1)$, corresponding
to the characters $u=e_2/e_1^2$ and $v=e_3/e_1^3$.
With $e_1^n$ as origin, the sign formula of
Theorem~\ref{thm:symmetric-sign-support} is represented by the refinement
\[
 q_n^{\mathrm{sym}}(j,k)=jk+(n+1)j+k\pmod2.
\]
Its polarization is $jk'+j'k$, the same mod-$2$ intersection form
as in Section~\ref{subsec:a2-signs}.

The relation between the affine quadratic functions is particularly
transparent in partition coordinates. The integral isomorphism
\[
 (i,j,k)\longmapsto\lambda=(i+j+k,j+k,k)
\]
maps $A_n^{\mathrm{sym}}$ to $A_n$; for nonnegative $i,j,k$,
it gives a partition of $n$ with $i,j,k$ columns of heights $1,2,3$.
Direct substitution gives
\begin{equation}\label{eq:partition-sign-identity}
 \lambda_1\lambda_2+\lambda_1\lambda_3+\lambda_2\lambda_3
 \equiv ij+j+k
 \equiv jk+(n+1)j+k\pmod2.
\end{equation}
Thus the two sign rules agree under this natural indexing.
This identifies their quadratic sign functions, not their
coefficient magnitudes or Newton polygons. The two toric
presentations have their own dimer realizations, and the Harnack
property of the symmetric quotient was established separately in
Section~\ref{sec:group-harnack}.

The odd-order zeros also have a toric interpretation. By
\eqref{eq:zero-third-boundary}, for odd $n$ the face $k=0$ of the
actual symmetric Newton polygon consists only of the vertex
corresponding to $e_1^n$. The admissible exponents with $k=0$, $j>0$
lie outside this polygon. Consequently
\[
 \supp P_n=\Delta_n^{\mathrm{sym}}\cap A_n^{\mathrm{sym}}
\]
still holds: the polygon is smaller, with no missing lattice points.
This is visible in Figure~\ref{fig:newton-support}.

\subsection{Coefficient rows in elementary symmetric functions}

Weighted homogeneity gives $2j+3k\le n$, hence
$0\le k\le\lfloor n/3\rfloor$. The coefficient rows in the
symmetric presentation are
\[
 F_n(u,v)=\sum_{k=0}^{\lfloor n/3\rfloor}Q_{n,k}(u)v^k,
 \qquad Q_{n,k}(u)=[v^k]F_n(u,v).
\]

\begin{corollary}\label{cor:group-coefficient-rows}
For every $n\ge1$ and every $0\le k\le\lfloor n/3\rfloor$,
$Q_{n,k}$ has only real roots, counted with multiplicity.
For $k\ge1$, its degree is
\[
 D_{n,k}=\left\lfloor\frac{n-3k}{2}\right\rfloor,
\]
and, when this degree is positive, all its roots have sign
$(-1)^{n+k}$.
The row $k=0$ is given exactly by
\[
 Q_{2m,0}(u)=(1-4u)^m,\qquad Q_{2m+1,0}(u)=1.
\]
\end{corollary}

\begin{proof}
For $n\ge4$, apply the coefficient-row theorem,
Theorem~\ref{thm:coefficient-rows}, to $F_n$ using
Theorem~\ref{thm:symmetric-harnack}. The cases $n\le3$ follow from
the explicit formulas above. For $k=0$, setting $e_1=1$ and
$e_2=u$ in \eqref{eq:zero-third-boundary} gives the stated formulas.
For $k\ge1$, Theorem~\ref{thm:symmetric-sign-support} makes the
degree exactly $D_{n,k}$ and the constant coefficient nonzero.
If
\[
 Q_{n,k}^{\mathrm{abs}}(s)=\sum_{j=0}^{D_{n,k}}
       \left|b_{n-3k-2j,j,k}^{(n)}\right|s^j,
\]
then the sign formula says
\begin{equation}\label{eq:row-sign-correction}
 Q_{n,k}(u)=(-1)^kQ_{n,k}^{\mathrm{abs}}\bigl((-1)^{n+k+1}u\bigr).
\end{equation}
By Corollary~\ref{cor:lattice-pf}, the roots of $Q_{n,k}^{\mathrm{abs}}$ are
negative. Equation~\eqref{eq:row-sign-correction} gives the claimed
root signs, and the same corollary supplies total nonnegativity
and Newton's inequalities for the absolute rows.
\end{proof}

Multiplicities are essential in the statement. Already the row
$Q_{2m,0}$ has a root of multiplicity $m$ at $u=1/4$. The argument
does not assert that all other rows have simple roots.

\begin{example}\label{ex:radical-symmetric-rows}
Homogeneity and symmetry of a minimal polynomial do not by themselves
imply the conclusion of Corollary~\ref{cor:group-coefficient-rows},
even when its roots are explicit nested radicals. Consider
\[
 g(x,y,z)=x^4+y^4+z^4+3(x^2y^2+x^2z^2+y^2z^2).
\]
This polynomial is homogeneous and fully symmetric. It is the minimal
polynomial over $\mathbb Q(x,y)$ of the degree-one homogeneous radical
\[
 \alpha(x,y)=
 \sqrt{\frac{-3(x^2+y^2)+\sqrt{5x^4+6x^2y^2+5y^4}}{2}}.
\]
Here $z$ is the polynomial variable; the radical involves only $x,y$.
The quadratic formula applied to $z^2$ gives $g(x,y,\alpha)=0$.
To check minimality, put $s=x^2+y^2+z^2$. The partial derivatives are
$2x(3s-x^2)$ and their cyclic counterparts. At a common zero, each
nonzero coordinate has square $3s$. If there are $k$ such coordinates,
then $s=3ks$, forcing $s=0$ and hence all coordinates to vanish.
Thus the projective quartic is smooth, so $g$ is absolutely irreducible.

In elementary symmetric coordinates,
\[
 g(x,y,z)=G(e_1,e_2,e_3)
 =e_1^4-4e_1^2e_2+5e_2^2-2e_1e_3.
\]
Consequently,
\[
 [v^0]G(1,u,v)=1-4u+5u^2
 =5\left(u-\frac25\right)^2+\frac15,
\]
whose roots are $(2\pm i)/5$. The row $[z^2]g(1,u,z)=3(1+u^2)$
also has nonreal roots. Hence this example does not address preservation
when all original-coordinate rows are assumed to be real-rooted.

The radical lies outside $\mathbb Z[x^{1/n},y^{1/n}]$ for every $n$.
Indeed, a polynomial expression with integer coefficients would, on
setting both $n$th-root variables to $1$, give an integer root of
$g(1,1,z)=(z^2+1)(z^2+5)$, which has no real roots.
\end{example}

\begin{example}\label{ex:pure-radical-symmetric-rows}
The preceding example uses nested radicals. The same failure occurs
within $\mathbb Z[x^{1/4},y^{1/4}]$ if homogeneity is dropped. Consider
\[
 \beta(x,y)=(1+x^{1/4}+y^{1/4})^4
 \in\mathbb Z[x^{1/4},y^{1/4}].
\]
This radical involves only $x,y$. Introducing $z$ as the polynomial
variable, its minimal polynomial over $\mathbb Q(x,y)$ is
\[
 h(x,y,z)=\prod_{\zeta^4=\eta^4=1}
 \bigl[z-(1+\zeta x^{1/4}+\eta y^{1/4})^4\bigr]
 \in\mathbb Z[x,y,z].
\]
The sixteen displayed conjugates over $\mathbb C(x,y)$ are distinct.
Indeed, equality of two fourth powers makes the corresponding linear
forms differ by a fourth root of unity. Their constant terms force
that root of unity to be $1$, and their remaining coefficients then
identify the two forms. Thus $h$ is irreducible and has degree $16$
in $z$. The equation $h=0$ says that there exist $r,s,t$ with
$x=r^4$, $y=s^4$, $z=t^4$, and $r+s+t=1$.
This condition is invariant under permutations of $x,y,z$;
irreducibility and $h(0,0,0)=1$ therefore make $h$ itself symmetric.
The nonzero constant term also shows that $h$ is not homogeneous.

Write $h(x,y,z)=H(e_1,e_2,e_3)$. To compute a coefficient row, put
$\sigma=rs+rt+st$ and $\tau=rst$. Newton's identities give
\[
 \begin{aligned}
 e_1&=1-4\sigma+2\sigma^2+4\tau,\\
 e_2&=\sigma^4-4\sigma^2\tau+(2+4\sigma)\tau^2,
 & e_3&=\tau^4.
 \end{aligned}
\]
On $e_1=1$ we have $\tau=\sigma-\sigma^2/2$. Eliminating $\sigma$
then gives
\[
 \begin{aligned}
 H(1,u,v)=2^8\operatorname{Res}_{\sigma}\bigl(&
 \sigma^2(2\sigma^3-\sigma^2-4\sigma+4)-2u,\\
 &\sigma^4(\sigma-2)^4-16v\bigr).
 \end{aligned}
\]
The two equations in the resultant express $u,v$ as polynomials in
$\sigma$ of coprime degrees $5$ and $8$, so this parametrization is birational. The product for
$h$ has total degree $16$, hence $\deg_uH(1,u,v)\le8$; since the
resultant has degree $8$ in $u$, no additional power occurs.
Setting $z=0$ in the product gives $H(1,u,0)=16^4u^4(u-16)^4$,
which fixes the scalar.
Extracting the coefficient of $v^2$ yields
\[
 \begin{aligned}
 [v^2]H(1,u,v)&=2^{21}q(u),\\
 q(u)&=31131u^4-48480u^3+255232u^2-40960u+32768.
 \end{aligned}
\]
This quartic has no real zeros, since
\[
 \begin{aligned}
 q(u)={}&(24240u^2+20480)(u-1)^2\\
        &+6891u^4+210512u^2+12288>0
        \qquad(u\in\mathbb R).
 \end{aligned}
\]
The original-coordinate rows do not all have real roots either:
\[
 [z^{13}]h(1,y,z)=-16(35y^3-550y^2+9576y-480).
\]
The derivative of the cubic in parentheses is strictly positive
on $\mathbb R$, so the cubic has exactly one real root and two nonreal
roots. Thus this example disproves the sufficiency of radicality and
symmetry; it does not address preservation under the additional
hypothesis that all original-coordinate rows are real-rooted.
\end{example}

\Needspace{13\baselineskip}
\subsection{Examples and the arithmetic question}

The first members $F_n$ with a two-dimensional Newton polygon are
\begin{align*}
 F_4(u,v)&=(1-4u)^2-128v,\\*
 F_5(u,v)&=1+625(5u-1)v,\\*
 F_6(u,v)&=(1-4u)^3-162(76u+17)v+185193v^2,\\*
 F_7(u,v)&=1-2401(343u^2-98u+5)v+5764801v^2.
\end{align*}
These low-order polynomials are already listed in
\cite[\S 5]{Buc06}. For instance,
\[
 Q_{7,1}(u)=-7^4(343u^2-98u+5)
\]
has the two positive roots
\[
 \frac{7-\sqrt{14}}{49},\qquad
 \frac{7+\sqrt{14}}{49}.
\]
For even order, $Q_{6,1}(u)=-162(76u+17)$ has the negative
root $-17/76$, whereas $Q_{6,0}(u)=(1-4u)^3$ has the positive
root $1/4$ with multiplicity three. These examples exhibit both the
parity dependence and the need to count multiplicities.

The coefficient laws concern support, signs, and real zeros. They
complement the arithmetic properties of $p_n$. For prime $n\ge5$,
Buchstaber and Kornev prove that
\[
 p_n(x,y,z)-(x+y+z)^n
\]
is divisible by $n^4xyz$
\cite[Theorem 12]{BuchstaberKornev2026}.
Equivalently,
$P_n-e_1^n\in n^4e_3\mathbb Z[e_1,e_2,e_3]$.
The prime-power divisibility
question in \cite[Conjecture 3.3(1)]{BardakovKozlovskaya2023}
is a separate arithmetic assertion. The Harnack argument proves
the even nonvanishing assertion of part~(2), together with the exact
odd-order vanishing law and the sign formula for every order.

\section{Logarithmic Coefficient Arcs}
\label{sec:log-arcs}

The plots of logarithmic absolute coefficients have a natural
decomposition into consecutive rows. We make the reversed lexicographic
order explicit: first decrease $k$, and for each fixed $k$ decrease $j$;
the remaining exponent is $i=n-2j-3k$. To record zero coefficients as
well, initially retain every admissible triple. Put
\[
 m=\left\lfloor\frac n3\right\rfloor,\qquad
 D_{n,k}=\left\lfloor\frac{n-3k}{2}\right\rfloor.
\]
With positions numbered from $1$, row $k$ starts at
\begin{equation}\label{eq:log-arc-start}
 I_{n,k}=1+\sum_{\ell=k+1}^{m}(D_{n,\ell}+1)
 =1+\frac{h(h+1)}2+
       \left\lfloor\frac{(h+\rho-1)^2}{4}\right\rfloor,
 \qquad n=3m+\rho,\quad h=m-k,
\end{equation}
where $\rho\in\{0,1,2\}$. Its length is $D_{n,k}+1$, and its
position $I_{n,k}+r$ corresponds to $j=D_{n,k}-r$.
The total number of admissible positions is
\[
 N_n=\sum_{k=0}^{m}(D_{n,k}+1)
     =\left\lfloor\frac{n^2+6n+12}{12}\right\rfloor.
\]

For a row with no zero coefficients, write
\[
 m_j=\left|b_{n-3k-2j,j,k}^{(n)}\right|,
 \qquad D=D_{n,k},\qquad
 \lambda_{n,k}(r)=\log m_{D-r}\quad(0\le r\le D).
\]
Its \emph{finite coefficient arc} is the polygonal chain through
$(I_{n,k}+r,\lambda_{n,k}(r))$. A row of length one gives a single
point.
Figure~\ref{fig:log-arcs} illustrates this row decomposition for
$n=28$ and $n=29$.

\begin{proposition}[Concavity of the coefficient arcs]
\label{prop:logarithmic-arcs}
For $1\le k\le\lfloor n/3\rfloor$, and also for $k=0$ when $n$ is even, the finite
coefficient arc is concave. More precisely, for $1\le r<D$,
\begin{equation}\label{eq:log-arc-curvature}
 \lambda_{n,k}(r+1)-2\lambda_{n,k}(r)+\lambda_{n,k}(r-1)
 \le
 -\log\frac{(r+1)(D-r+1)}{r(D-r)}<0.
\end{equation}
Equivalently, the successive edge slopes strictly decrease when
$D\ge2$.
The binomial-normalized logarithms
\[
 \lambda_{n,k}(r)-\log\binom Dr
\]
form a concave sequence as well, with a non-strict inequality in
general. The coefficient magnitudes in each row are unimodal;
their maximum is attained at one position or at two adjacent positions.
\end{proposition}

\begin{proof}
The nonvanishing assertion is Theorem~\ref{thm:symmetric-sign-support}.
Apply \eqref{eq:newton-row-inequalities} to the magnitudes $m_j$,
take logarithms, and set $j=D-r$. This gives both the normalized concavity and
\eqref{eq:log-arc-curvature}. Thus consecutive logarithmic slopes
strictly decrease when $D\ge2$, proving unimodality and allowing at
most one zero slope. The cases $D\le1$ are immediate.
\end{proof}

The signs impose a separate parity pattern on each arc.
By \eqref{eq:row-sign-correction}, they are constant when $n+k$ is odd
and alternate when $n+k$ is even. Taking absolute values removes
this pattern. For odd $n$, the last row is exceptional:
$Q_{n,0}=1$. With the convention $\log0=-\infty$, its first
$D_{n,0}=(n-1)/2$ positions have value $-\infty$ and its final
position $N_n$, corresponding to $e_1^n$, has value $0$.
Thus this row contributes just a single finite point, rather than
an additional finite arc of length $D_{n,0}+1$. If the zero coefficients
are removed from the ordering and the remaining positions are
renumbered consecutively, the earlier arc positions are unchanged
and this last point moves to position $N_n-D_{n,0}$.

For even $n=2d$, the last arc is explicit:
\begin{equation}\label{eq:terminal-binomial-arc}
 \lambda_{2d,0}(r)
 =\log\binom dr+(d-r)\log4,\qquad 0\le r\le d.
\end{equation}
Its binomial-normalized logarithm is affine, so equality holds in
the normalized concavity inequality throughout this row.
For example, at $n=8$ the reversed magnitudes in row $k=0$ are
$(256,256,96,16,1)$. A two-position maximum can therefore occur.

Concavity is a statement about the individual arcs, not about their
concatenation. Already at $n=4$ the prescribed order gives the
magnitudes
\[
 (128,16,8,1),
\]
corresponding to $e_1e_3,e_2^2,e_1^2e_2,e_1^4$.
Their logarithms are $(7,4,3,0)\log2$, whose second difference
at the second position is $2\log2>0$.
Thus the complete ordered plot need not be concave. Comparing the
heights of different arcs requires an additional coefficient estimate.

\begin{corollary}[Concavity in every lattice direction]
\label{cor:lattice-log-concavity}
Let $F=\sum_m a_mx^{m_1}y^{m_2}$ be a real Harnack polynomial.
If the lattice points of a nonempty primitive lattice-line section
of $\Delta(F)$ are $m_0,m_0+v,\ldots,m_0+Dv$, then
\[
 j\longmapsto\log|a_{m_0+jv}|-\log\binom Dj
\]
is concave. The unnormalized logarithms satisfy
\eqref{eq:log-arc-curvature}, with $j$ in place of $r$, and the
absolute coefficients are unimodal with at most two adjacent maxima.
\end{corollary}

\begin{proof}
Take logarithms in \eqref{eq:newton-row-inequalities} and
\eqref{eq:newton-explicit-factor}, supplied for every such section
by Corollary~\ref{cor:lattice-pf}.
\end{proof}

\section{The First Coefficient is Strictly Maximal}
\label{sec:maximal-coefficient}

We use the decreasing lexicographic order of $(k,j,i)$ fixed in
Section~\ref{sec:log-arcs}. For a polynomial or an absolutely summable
Laurent series $f$, let $\|f\|_1$ be the sum of its absolute coefficients
in the displayed variables. We write $f\preceq g$ when every
coefficient of $g-f$ is nonnegative, and $f\succeq0$ when all its
coefficients are nonnegative.

All power series below are expanded at the origin; logarithms of
series with constant term $1$ have constant term $0$.
The notation $f_{\ge2}$ retains terms of total degree at least $2$.
We write $\operatorname{res}_{u=\beta}$ for a complex residue.

\begin{theorem}\label{thm:max-first}
For every $n\ge1$, the first monomial is
\[
 \mathfrak m_n=\begin{cases}
 e_3^m,&n=3m,\\
 e_1e_3^m,&n=3m+1,\\
 e_2e_3^m,&n=3m+2.
 \end{cases}
\]
Write $\lambda_n=[\mathfrak m_n]P_n$ and $L_n=|\lambda_n|$.
Then $L_n>0$ and, summing over all other admissible triples,
\begin{equation}\label{eq:max-strict-dominance}
 \sum_{\substack{i+2j+3k=n\\e_1^ie_2^je_3^k\ne \mathfrak m_n}}
       |b_{i,j,k}^{(n)}|<L_n.
\end{equation}
In particular, the maximum absolute coefficient is attained only
at $\mathfrak m_n$.
\end{theorem}

\begin{proof}
The cases $n\le3$ are immediate. In this proof, $x,y$ denote the
elementary symmetric variables $e_1,e_2$ after setting $e_3=1$.
Weighted homogeneity gives
$\|P_n(x,y,1)\|_1=\|P_n\|_1$. For $n\ge4$, take
$r_1+r_2+r_3=0$, $r_1r_2r_3=1$, and use
$\tau=r_1r_2+r_2r_3+r_3r_1$ as the parameter in this proof.
Thus $s_2=-\tau$, $s_3=1$, and the parameter of
Section~\ref{sec:group-harnack} equals $-\tau^{-3}$. Put
$S=r_1^n+r_2^n+r_3^n$ and
$T=(r_1r_2)^n+(r_2r_3)^n+(r_3r_1)^n$.
Lemma~\ref{lem:HB-roots} gives the root separation used below.
By the generic-fibre calculation in
Proposition~\ref{prop:group-parametrization}, the remaining ambiguity
is common multiplication by $\mu_n\cap\mu_3$, where
$\mu_j=\{\zeta\in\mathbb C:\zeta^j=1\}$.
This acts by $\tau\mapsto\zeta^2\tau$, so the invariant parameter is $\tau$
if $3\nmid n$, and $u=\tau^3$ otherwise. Elimination in this parameter
therefore introduces no extraneous power.

\smallskip
\noindent\emph{First suppose $n\equiv\delta\pmod3$, where
$\delta=\pm1$.}
After interchanging $S,T$ and replacing $\tau$ by $-\tau$ when
$\delta=-1$, and then replacing $\tau$ by $\tau/n$, write
\[
 S=\tau^2A(\tau^3),\qquad T=\tau B(\tau^3),\qquad
 R=\operatorname{Res}_\tau(S-x,T+y),\qquad \lambda_R=[x^1y^0]R.
\]
Here $R$ is a nonzero scalar multiple of $P_n(x,-y,1)$ or
$P_n(-y,x,1)$, respectively. The zeros of $A,B$ are positive and
negative, respectively, and their first coefficients satisfy
\[
 \begin{aligned}
 &\gamma=A(0)=\frac{n-\delta}{6n},\quad B(0)=1,
   \qquad \frac18\le\gamma\le\frac14,\\
 &C=B'(0)=\frac{(n-\delta)(n+2\delta)(n+5\delta)}{648n^3}
   \le\frac1{256},\\
 &D=-\frac{A'(0)}{A(0)}
 =\frac{(n+2\delta)(n-4\delta)(n-7\delta)}{1620n^3}
   \le\frac1{512}.
 \end{aligned}
\]

These coefficients follow from \eqref{eq:power-sum-expansion} and
\eqref{eq:B-coefficients}.

Let $\xi(y)$ be the unique power series satisfying
$\xi(0)=0$ and $\xi B(-\xi^3)=y$.
Separating the root $\tau=-\xi(y)$ of $T+y$ gives
\[
 \frac{R}{\lambda_R x}=(1-\Phi(y)/x)e^{-G(x,y)},\qquad
 \Phi(y)=\xi(y)^2A(-\xi(y)^3),\quad G(0,0)=0.
\]
We record the coefficient estimate needed for $G$ in one calculation.
For $\ell\ge1$ and $f$ holomorphic near the zeros of $B$, let
$\mathcal D_\ell(f)=\sum_{B(\beta)=0}\operatorname{res}_{u=\beta}
f(u)\,du/B(u)^\ell$; an empty sum is zero.
For nonconstant $B$, this is a positive multiple of the Hermite
divided difference at its negative zeros, each repeated $\ell$ times.
It is nonnegative on functions whose derivatives are all nonnegative
on the interval spanned by these zeros. With $A,A'$ evaluated at $u$,
differentiating the product formula for $R$ gives, for $k\ge0$ and
$d=(2k+\ell)/3\in\mathbb Z$,
\[
 \begin{aligned}
 [x^ky^\ell]G
 &=\frac1\ell\mathcal D_\ell\!\left(
 2(-u)^{-d-1}A^{-k}+3(-u)^{-d}\frac{-A'}{A^{k+1}}\right)\\
 &\le\frac{\gamma^{-k}}\ell
 \left(2\binom{\ell+d-1}{d}C^d
       +3D\binom{\ell+d-2}{d-1}C^{d-1}\right).
 \end{aligned}
\]
The coefficient vanishes when $3\nmid 2k+\ell$, and is always
nonnegative. The summands in the integrand have nonnegative
derivatives for $u<0$. For the inequality, replace reciprocal
$A$-factors by their values at zero: for each positive zero $\alpha$
of $A$ and $p\ge1$, telescope
$(-u)^{-p}/\alpha-(-u)^{-p}/(\alpha-u)
=(-u)^{-(p-1)}/[\alpha(\alpha-u)]$.
The comparison differences also have nonnegative derivatives.
Then use
$\mathcal D_\ell((-u)^{-p})=[z^{p-1}]B(-z)^{-\ell}$ and
$B(-z)^{-\ell}\preceq(1-Cz)^{-\ell}$.

If $C=0$, then $G=0$. Otherwise, these bounds, including the pure
$x$-terms, are bounded by $1+3D/(2C)$ times the terms with
nonnegative exponent of $x$ in
\[
 -\log\left(1-\gamma y^2/x-(2C/\gamma)xy-(C^2/\gamma^3)x^3\right).
\]
Indeed, the first summand is the exact coefficient for
$A=\gamma$, $B=1+Cu$; the second has ratio at most $3D/(2C)$.
For pure $x$-terms use
$\sum_{B(\beta)=0}|\beta|^{-2}A(\beta)^{-3}\le C^2/\gamma^3$.
The series converge because $\gamma+2C/\gamma+C^2/\gamma^3\le41/128<1$.
Consequently
\[
 G(1,1)\le
 \frac{(2C+3D)/\gamma+C(C+3D/2)/\gamma^3}
 {1-\gamma-2C/\gamma-C^2/\gamma^3}
 \le\frac{21}{116}<\frac15.
\]
Successive substitution in $\xi=y/B(-\xi^3)$ gives $\xi\succeq0$.
Since $A(-u)\succeq0$, we also have $\Phi\succeq0$.
The iteration is bounded at $y=1$ by $\rho_*=4/3$, since
$\rho_*B(-\rho_*^3)\ge\rho_*(1-C\rho_*^3)>1$. Hence
\[
 \Phi(1)\le\gamma\rho_*^2e^{D\rho_*^3}<\frac12,
 \qquad \frac{\|R\|_1}{|\lambda_R|}
 \le(1+\Phi(1))e^{G(1,1)}<\frac32e^{1/5}<2.
\]
This proves the claim for $3\nmid n$.

\smallskip
\noindent\emph{Now let $n=3m$.}
Write $S=A(u)$, $T=B(u)$, $u=\tau^3$, and
$F(x,y)=\operatorname{Res}_u(A-x,B-y)$.
Here $A(0)=B(0)=3$, the zeros of $A$ are positive, and those of $B$
are negative. Put $G=-\log(F/F(0,0))$. Its pure $x$- and
$y$-coefficients are positive by the resultant product formula.
For $k,\ell\ge1$, the residue functional above, now formed with this $B$,
gives
\[
 [x^ky^\ell]G
 =\frac1\ell\mathcal D_\ell\!\left(\frac{-A'}{A^{k+1}}\right)\ge0,
\]
since the integrand has nonnegative derivatives on the negative real
axis. Thus $G\succeq0$.
The three components of the slice $e_3=1$, related by
$(x,y)\mapsto(\zeta_3x,\zeta_3^2y)$, give
\[
 \frac{P_{3m}(x,y,1)}{P_{3m}(0,0,1)}
 =\prod_{j=0}^2\frac{F(\zeta_3^jx,\zeta_3^{2j}y)}{F(0,0)},
 \qquad\zeta_3=e^{2\pi i/3}.
\]
The negative logarithm $H$ of the normalized polynomial on the
left is obtained from $3G$ by retaining exactly the monomials
$x^ky^\ell$ with $k+2\ell\equiv0\pmod3$.
Hence $H\succeq0$, it has no linear terms, and
$H(1,1)\le3G_{\ge2}(1,1)$.

On the diagonal $x=y=w$, subtracting the equations
$A(u)=w$ and $B(u)=w$ gives
\[
 \frac{F(w,w)}{F(0,0)}=
 \prod_{\zeta^m=1}(1-w/d_\zeta),\qquad
 d_\zeta=1+r^{3m}+s^{3m},\quad r+s=-1,\quad rs=\zeta^{-1}.
\]
Indeed, $S=T$ is equivalent to
$(r_1^n-1)(r_2^n-1)(r_3^n-1)=0$, giving
$u=\zeta^{-1}(1-\zeta)^3$; these $m$ values are distinct.
We have $d_1=3$. For $\zeta=e^{2\pi ik/m}$ with $1\le k<m$,
put $h=\min(k,m-k)\ge1$ and $\max(|r|,|s|)=e^v$.
The real and imaginary parts of the quadratic equation give
\[
 2\sinh v\le1,\qquad
 \frac{2h}{m}\le\sin\frac{\pi h}{m}
 \le2\sinh v\le\sqrt5\,v<3v.
\]
Thus $e^{3mv}>e^{2h}>7^h$ and
$|d_\zeta|>7^h-2\ge5\cdot7^{h-1}$, with at most two values per $h$.
Using $\psi(x)=-\log(1-x)-x\le x^2/[2(1-x)]$ for $0\le x<1$,
we obtain
\[
 H(1,1)\le3\left(\psi(1/3)+
 2\sum_{h\ge1}\psi\bigl((5\cdot7^{h-1})^{-1}\bigr)\right)
 \le\frac{129}{320}<\log2.
\]
Finally,
$\|P_{3m}\|_1/|\lambda_{3m}|\le e^{H(1,1)}<2$.
In both cases, removing the first coefficient from the norm proves
\eqref{eq:max-strict-dominance}.
\end{proof}

\subsection{Quadratic growth of the logarithmic peak}
\label{subsec:peak-growth}

The height of the coefficient plots has a natural dimer interpretation.
By Theorem~\ref{thm:max-first}, their peak is $\log L_n$.

\begin{proposition}\label{prop:coefficient-peak-growth}
As $n\to\infty$,
\begin{equation}\label{eq:coefficient-peak-growth}
 \frac{\log L_n}{n^2}\longrightarrow
 \mathfrak h:=\frac1{(2\pi)^2}
 \int_0^{2\pi}\!\int_0^{2\pi}
 \log|1+e^{i\theta}+e^{i\phi}|\,\dd\theta\,\dd\phi
 =0.3230659472\ldots.
\end{equation}
\end{proposition}

\begin{proof}
Let $Z_n$ be the number of perfect matchings of the uniform
$n\times n$ honeycomb torus. By \eqref{eq:group-honeycomb}, the absolute
coefficients of $p_n(x,y,1)$ count matchings of the respective fluxes.
Homogeneity makes dehomogenization injective on its monomials, so
\[
 Z_n=\|p_n\|_{1,x},
\]
where $\|\cdot\|_{1,x}$ is the sum of absolute coefficients in $x,y,z$.
Write $\|\cdot\|_{1,e}$ for the analogous norm in $e_1,e_2,e_3$.
Since $\|e_1\|_{1,x}=\|e_2\|_{1,x}=3$ and $\|e_3\|_{1,x}=1$,
weighted homogeneity and Theorem~\ref{thm:max-first} give
\[
 Z_n\le 3^n\|P_n\|_{1,e}<2\cdot3^nL_n.
\]

For the converse comparison, put $\pi_r=x^r+y^r+z^r$.
Newton's recurrence
\[
 \pi_r=e_1\pi_{r-1}-e_2\pi_{r-2}+e_3\pi_{r-3}
 \qquad(r\ge4),
\]
and the initial norms
$\|\pi_1\|_{1,e}=1$, $\|\pi_2\|_{1,e}=3$, $\|\pi_3\|_{1,e}=7$
give $\|\pi_r\|_{1,e}\le2^r$ for $r\ge1$.
For $i\ge j\ge k\ge0$, let $m_{i,j,k}$ be the sum of the distinct
monomials obtained by permuting the exponents of $x^iy^jz^k$.
Then $m_{i,j,k}=e_3^k m_{i-k,j-k,0}$.
The first identity below holds for $i>j>0$, and the other two for $i>0$:
\[
 m_{i,j,0}=\pi_i\pi_j-\pi_{i+j},\qquad
 m_{i,i,0}=\frac{\pi_i^2-\pi_{2i}}2,
 \qquad m_{i,0,0}=\pi_i;
\]
also $m_{0,0,0}=1$. Thus each degree-$n$ monomial symmetric
function has elementary-coordinate norm at most $2^{n+1}$.
Expanding $p_n=\sum_\lambda a_\lambda^{(n)}m_\lambda$ over partitions
$\lambda=(i,j,k)$ of $n$, with
$a_\lambda^{(n)}=a_{i,j,k}^{(n)}$, gives
$\sum_\lambda|a_\lambda^{(n)}|\le\|p_n\|_{1,x}$, and consequently
\[
 L_n\le\|P_n\|_{1,e}\le2^{n+1}Z_n.
\]
We have proved the explicit comparison
\begin{equation}\label{eq:peak-partition-comparison}
 \frac{Z_n}{2\cdot3^n}<L_n\le2^{n+1}Z_n.
\end{equation}
The dimer free-energy theorem
\cite[Theorem~3.5]{KOS2006}, applied to the fundamental honeycomb
polynomial $1+x+y$, gives $n^{-2}\log Z_n\to\mathfrak h$.
The logarithms of the comparison factors in
\eqref{eq:peak-partition-comparison} are $O(n)$, so dividing by
$n^2$ proves the limit.
Jensen's formula reduces its constant to
\[
 \mathfrak h=\frac2\pi\int_0^{\pi/3}\log(2\cos t)\,\dd t,
\]
which gives the displayed numerical value.
\end{proof}

\bigskip
\noindent\begin{minipage}{\linewidth}
{\itshape Mikhail Kornev}\\
Steklov Mathematical Institute of the Russian Academy of Sciences\\
HSE University\\
Email: \href{mailto:mkorneff@mi-ras.ru}{\texttt{mkorneff@mi-ras.ru}}
\end{minipage}
\end{document}